\documentclass[12pt,a4paper]{article}
\usepackage[T1]{fontenc}
\usepackage[utf8]{inputenc}
\usepackage{lmodern}
\usepackage[a4paper,margin=25mm]{geometry}
\usepackage{amsmath,amssymb,amsthm}
\usepackage{graphicx,xcolor,tikz}
\usepackage{microtype}
\usepackage[hidelinks]{hyperref}
\hypersetup{pdftitle={2-fold L-bar(3,2,1)-labeling of graphs},pdfsubject={Revised manuscript, September 5, 2026}}
\usepackage{url}
\newcommand{\Lb}{\overline{L}}
\newcommand{\blam}{\overline{\lambda}}

\newcommand{\AcB}[2]{\overline{A_{#1}(#2)}}
\newcommand{\cp}{\square}
\DeclareMathOperator{\diam}{diam}
\newcommand{\doi}[1]{\href{https://doi.org/#1}{\nolinkurl{doi:#1}}}
\newtheorem{theorem}{Theorem}[section]
\newtheorem{lemma}[theorem]{Lemma}
\newtheorem{corollary}[theorem]{Corollary}
\newtheorem{proposition}[theorem]{Proposition}
\makeatletter
\renewenvironment{proof}[1][proof:]{\par\pushQED{\qed}\normalfont
  \topsep6pt\relax\trivlist\item[\hskip\labelsep\bfseries #1]\ignorespaces
}{\popQED\endtrivlist\@endpefalse}
\makeatother

\newcounter{claim}[theorem]
\newcommand{\claimlabel}[2]{\par\medskip\noindent\refstepcounter{claim}\label{#1}\textbf{Claim \theclaim.}\ #2\par\smallskip\noindent\textbf{proof of Claim \ref{#1}:}\ }
\newcommand{\unnumberedclaim}[2]{\par\medskip\noindent\textbf{Claim.}\ #2\par\smallskip\noindent\textbf{proof of the claim:}\ }
\newcommand{\claimend}{\unskip\nobreak\hfill\ensuremath{\square}\par}
\input{glyphtounicode}
\usepackage{authblk}
\usepackage{placeins}

\author[1]{Fei-Huang Chang\thanks{%
Email: \texttt{cfh@gms.ndhu.edu.tw}.
Supported by the National Science and Technology Council,
Taiwan, under grant NSTC 115-2115-M-259-003.}}

\author[2]{Ma-Lian Chia\thanks{%
Corresponding author.
Email: \texttt{mlchia@ntnu.edu.tw}.}}

\author[1]{Zi-Xuan Huang\thanks{%
Email: \texttt{zixuanh2000@gmail.com}.}}

\author[1]{David Kuo\thanks{%
Email: \texttt{davidk@gms.ndhu.edu.tw}.
Supported by the National Science and Technology Council,
Taiwan, under grant NSTC 112-2115-M-259-001.}}

\affil[1]{%
Department of Applied Mathematics,
National Dong Hwa University\\
Hualien 974301, Taiwan}

\affil[2]{%
Academy of Preparatory Programs for Overseas Compatriot Students\\
National Taiwan Normal University,
New Taipei City 244014, Taiwan}
\title{Some exact values and bounds for $2$-fold
$\overline{L}(3,2,1)$-labelings of graphs}

\date{July 4, 2024\\[.3em]\small Revised September 5, 2026}
\begin{document}
\maketitle
\begin{abstract}
We study $2$-fold $\Lb(3,2,1)$-labelings of graphs, which assign
two nonnegative integers to each vertex, with separation at least
three within each vertex, at least two between adjacent vertices,
and at least one between vertices at distance two.
We determine the minimum possible largest label for complete graphs,
complete bipartite graphs, paths, cycles, and rectangular grids
$P_m\cp P_n$ with $m,n\geq2$. We also obtain exact values for
several Cartesian products involving cycles.
For every tree $T$ of maximum degree $\Delta\geq3$, we prove
$2\Delta+3\leq\blam^2(T)\leq2\Delta+5$.
Our arguments combine constructions from ordinary $L(2,1)$-labelings,
counts of unused labels, and restrictions imposed by vertices
of maximum degree.
\end{abstract}

\section{Introduction}\label{sec:introduction}

All graphs considered in our results are finite and simple and have at least
one vertex. For vertices $u$ and $v$ of a graph $G$, we denote their distance
by $d_G(u,v)$, with $d_G(u,v)=+\infty$ if they lie in different components.
The complement of $G$ is denoted by $G^c$; we also write $\overline{K_m}$
for the complement of the complete graph $K_m$. Unless otherwise stated,
all labels are nonnegative integers.

In the channel assignment problem, frequency bands are assigned to
transmitters. Transmitters that are close to each other may interfere when
they use close frequencies, so the assigned channels must be sufficiently
separated. A weaker separation requirement can be imposed on transmitters
that are farther apart. These conditions motivate the $L(p,q)$-labeling
problem. For positive integers $p$ and $q$, an \emph{$L(p,q)$-labeling} of a
graph $G$ is a mapping $f\colon V(G)\to\mathbb{Z}_{\geq0}$ such that
$|f(u)-f(v)|\geq p$ whenever $d_G(u,v)=1$, and $|f(u)-f(v)|\geq q$ whenever
$d_G(u,v)=2$. A \emph{$k$-$L(p,q)$-labeling}, where $k$ is a nonnegative
integer, has all its labels in $\{0,1,\ldots,k\}$. The \emph{$L(p,q)$-labeling
number} $\lambda_{p,q}(G)$ is the smallest such $k$. We abbreviate
$\lambda_{2,1}(G)$ to $\lambda(G)$. Since a labeling can be translated so
that its minimum label is zero, this minimum largest label equals the
minimum span, where the span of a labeling is its largest label minus its
smallest label.

Griggs and Yeh~\cite{griggs1992} systematically studied the $L(2,1)$-labeling
problem. They proved that deciding whether a given graph has a
$k$-$L(2,1)$-labeling is \textbf{NP}-complete, and established
$\lambda(G)\leq\Delta(G)^2+2\Delta(G)$, where $\Delta(G)$ is the maximum
degree of $G$. Chang and Kuo~\cite{chang1996} gave a polynomial-time algorithm
for trees. Gon\c{c}alves~\cite{goncalves2005} proved
$\lambda(G)\leq\Delta(G)^2+\Delta(G)-2$ for $\Delta(G)\geq3$.
The same inequality holds when $\Delta(G)=2$: every component is a path or
a cycle, or an isolated vertex, and each admits an $L(2,1)$-labeling using
only $0,1,2,3,4$.

Cartesian products are a natural class for distance-two labelings.
Whittlesey, Georges, and Mauro~\cite{whittlesey1995} studied the
$\lambda$-number of hypercubes and related graphs, including products of
paths. Klav\v{z}ar and Vesel~\cite{klavzar2003} and Kuo and
Yan~\cite{kuo2004} studied $L(2,1)$-labelings of products of paths and
cycles. Schwarz and Troxell~\cite{schwarz2006} determined the values for
Cartesian products of two cycles. For broader accounts of this subject,
we refer to the surveys of Calamoneri~\cite{calamoneri2011} and
Yeh~\cite{yeh2006}.

Lin and Zhang~\cite{lin2012} studied $n$-fold $L(j,k)$-labelings and circular
$L(j,k)$-labelings of graphs. We use the following noncircular definition.
For two nonempty sets $A,B\subseteq\mathbb{Z}_{\geq0}$, let
$d(A,B)=\min\{|a-b|:a\in A,b\in B\}$. For a positive integer $n$, set
$S_n=\{X\subseteq\mathbb{Z}_{\geq0}:|X|=n\}$.
Given positive integers $n,p,q$, an \emph{$n$-fold $L(p,q)$-labeling} of $G$
is a mapping $f\colon V(G)\to S_n$ satisfying $d(f(u),f(v))\geq p$ when
$d_G(u,v)=1$, and $d(f(u),f(v))\geq q$ when $d_G(u,v)=2$.
It is an \emph{$n$-fold $k$-$L(p,q)$-labeling} if
$\max\bigl(\bigcup_{v\in V(G)}f(v)\bigr)\leq k$.
The minimum such nonnegative integer $k$ is the \emph{$n$-fold
$L(p,q)$-labeling number} $\lambda^n_{p,q}(G)$, and a labeling attaining it
is \emph{optimal}. We write $\lambda^n(G)=\lambda^n_{2,1}(G)$.
When $n=1$, this is the ordinary $L(p,q)$-labeling problem under the
identification of a singleton label set with its element.

Zhang and Lin~\cite{zhang2014} obtained upper and lower bounds for the
$n$-fold $L(p,1)$-labeling number of the triangular lattice and determined
its $n$-fold $L(2,1)$-labeling number for $n\geq3$.
Yeh~\cite{yeh2019} gave formulas for the $2$-fold $L(2,1)$-labeling numbers
of paths, cycles, wheels, and grids.
Tang~\cite{tang2019} studied $n$-fold $L(2,1)$-labelings of
edge-multiplicity-path-replacements, and Lv and Lin~\cite{luLin} studied
the corresponding $n$-fold $L(d,1)$-labelings.
Chang et al.~\cite{chang2024} gave a necessary and sufficient condition
for $\lambda^n(C_m\cp P_2)=4n+1$. They also determined
$\lambda^2(C_m\cp P_2)$ except for $m\in\{5,6,9\}$,
$\lambda^3(C_m\cp P_2)$ except for $m\in\{5,6,9,10,13,17\}$, and
$\lambda^2(P_m\cp P_k)$ except for $P_4\cp P_3$.

For a set $A\subseteq\mathbb{Z}_{\geq0}$ with $|A|\geq2$, its
\emph{dispersion} is $d(A)=\min\{|a-b|:a,b\in A,\ a\neq b\}$.
We set $d(\{a\})=+\infty$, so an internal separation requirement on a
singleton is vacuous. For positive integers $n,p,q,r$ with $p\geq q\geq r$,
an \emph{$n$-fold $\Lb(p,q,r)$-labeling} of $G$ is an $n$-fold
$L(q,r)$-labeling $f$ such that $d(f(v))\geq p$ for every $v\in V(G)$.
It is an \emph{$n$-fold $k$-$\Lb(p,q,r)$-labeling} if
$\max\bigl(\bigcup_{v\in V(G)}f(v)\bigr)\leq k$.
The smallest such $k$ is denoted by $\blam^n_{p,q,r}(G)$; a labeling that
attains this value is \emph{optimal}. We write
$\blam^n(G)=\blam^n_{3,2,1}(G)$. In particular,
$\blam^1_{p,q,r}(G)=\lambda_{q,r}(G)$ and $\blam^1(G)=\lambda(G)$.

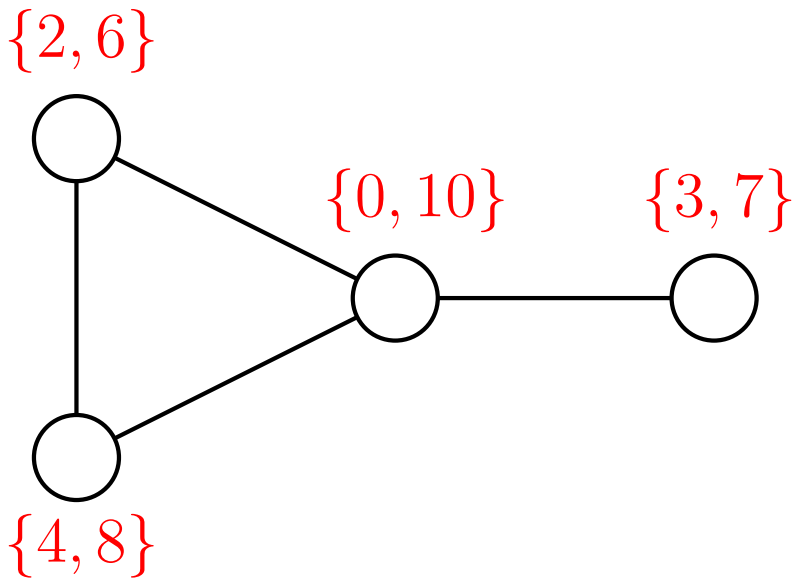
\begin{figure}[htbp]
\centering
\begin{tikzpicture}[x=1bp,y=1bp,line width=.8pt]
\coordinate (v0) at (114.172,19.527);
\coordinate (v1) at (114.172,79.303);
\coordinate (v2) at (173.948,49.415);
\coordinate (v3) at (233.723,49.415);
\draw (v0)--(v1);
\draw (v0)--(v2);
\draw (v1)--(v2);
\draw (v2)--(v3);
\draw[fill=white] (v0) circle[radius=7.970bp];
\draw[fill=white] (v1) circle[radius=7.970bp];
\draw[fill=white] (v2) circle[radius=7.970bp];
\draw[fill=white] (v3) circle[radius=7.970bp];
\node[anchor=base west,inner sep=0pt,outer sep=0pt,text=red] at (100.623,0.000) {$\{4,8\}$};
\node[anchor=base west,inner sep=0pt,outer sep=0pt,text=red] at (100.623,94.645) {$\{2,6\}$};
\node[anchor=base west,inner sep=0pt,outer sep=0pt,text=red] at (160.399,64.757) {$\{0,10\}$};
\node[anchor=base west,inner sep=0pt,outer sep=0pt,text=red] at (220.174,64.757) {$\{3,7\}$};
\end{tikzpicture}
\caption{A graph $G$ and a $2$-fold $10$-$\Lb(3,2,1)$-labeling of $G$.}
\label{fig:example}
\end{figure}

This definition is a specialization of the $n$-fold $t$-separated
$L(j_1,\ldots,j_m)$-labeling framework of Lin and Shen~\cite{lin2018}:
take $t=p$, $m=2$, $j_1=q$, and $j_2=r$.
The overline in our notation records the additional separation required
between labels assigned to the same vertex. Thus the three parameters
$p,q,r$ correspond to separation within a vertex and between vertices at
distances one and two, respectively. They do not refer to three successive
positive graph distances.
Figure~\ref{fig:example} illustrates a $2$-fold $10$-$\Lb(3,2,1)$-labeling.

This paper is based in part on the third author's master's thesis~\cite{Huang2024}
and extends the results obtained therein.
We study $2$-fold $\Lb(3,2,1)$-labelings of graphs in this paper.
Section~\ref{sec:preliminary} develops general bounds and gives exact
values for complete graphs and the Petersen graph.
We then determine the values for complete bipartite graphs, paths, and
cycles. For grids $P_m\cp P_n$ with $m\geq n\geq2$, we obtain exact values
except for $P_3\cp P_3$ and $P_4\cp P_3$, for which we prove bounds between
$12$ and $13$. We also treat specified products involving cycles and give
bounds in terms of the maximum degree for trees.
Our arguments use constructions from ordinary $L(2,1)$-labelings, counts
of unused labels, and restrictions at vertices of maximum degree.

\section{Preliminaries}\label{sec:preliminary}

We first fix some notation and establish basic properties that will be used later.

\begin{lemma}\label{lem:subgraph}
If $H$ is a subgraph of $G$, then $\blam^n_{p,q,r}(H)\leq\blam^n_{p,q,r}(G)$.
\end{lemma}

\begin{proof}
Restrict an optimal labeling of $G$ to $V(H)$. Each edge of $H$ is an edge of
$G$, and two vertices at distance $2$ in $H$ are at distance $1$ or $2$ in $G$.
Their label sets therefore have distance at least $q\geq r$ or at least $r$,
respectively. The dispersion at each retained vertex is unchanged.
\end{proof}

From now on, for convenience, for a given nonempty set $A\subseteq\mathbb{N}\cup\{0\}$
and two integers $b$ and $c$, we use $b+cA$ to denote the set $\{b+ca:a\in A\}$.

\begin{lemma}\label{lem:reflection}
If $f$ is an $n$-fold $k$-$\Lb(3,2,1)$-labeling of $G$, then the mapping
$f':V(G)\to S_n$, defined by $f'(v)=k-f(v)$, is also an $n$-fold $k$-$\Lb(3,2,1)$-labeling of $G$.
\end{lemma}

\begin{proof}
The map $a\mapsto k-a$ is an isometry of $\{0,1,\ldots,k\}$ onto itself.
It preserves the cardinality and dispersion of every nonempty subset, including
singletons under our convention, and preserves the distance between any two
such subsets. Thus all labeling conditions are preserved.
\end{proof}

\begin{lemma}\label{lem:stacking}
If $G$ is a graph with at least one edge, then $\blam^n_{p,q,r}(G)\leq\lambda_{q,r}(G)+(n-1)l$,
where $l=\max\{p,\lambda_{q,r}(G)+q\}$.
\end{lemma}

\begin{proof}
Let $f$ be an optimal $L(q,r)$-labeling of $G$, and let $k=\lambda_{q,r}(G)+(n-1)l$.
Consider the mapping $f':V(G)\to S_n$ defined by $f'(v)=\{f(v)+il:i=0,1,...,n-1\}$
for all $v\in V(G)$. Labels at the same vertex in different layers differ by
at least $l\geq p$. Within a layer, the edge and distance-$2$ conditions follow
from $f$. Between different layers, any two labels differ by at least
$l-\lambda_{q,r}(G)\geq q\geq r$. All labels lie between $0$ and $k$, so $f'$
is an $n$-fold $k$-$\Lb(p,q,r)$-labeling of $G$. Hence $\blam^n_{p,q,r}(G)\leq k=\lambda_{q,r}(G)+(n-1)l$.
\end{proof}

A graph $G$ with $\lambda(G)=k>0$ is said to be \emph{$k$-extendable} if there exists
a $k$-$L(2,1)$-labeling $f$ of $G$ such that $\{f(u),f(v)\}\neq\{0,k\}$ for all $uv\in E(G)$.

\begin{corollary}\label{cor:extendablebound}
If $G$ is a graph with at least one edge, then $\blam^n(G)\leq n\lambda(G)+2n-2$.
Moreover, if $G$ is $\lambda(G)$-extendable, then $\blam^n(G)\leq n\lambda(G)+n-1$.
\end{corollary}

\begin{proof}
$\blam^n(G)\leq n\lambda(G)+2n-2$ follows from Lemma~\ref{lem:stacking}. If $G$ is $\lambda(G)$-extendable,
then there exists an optimal $\lambda(G)$-$L(2,1)$-labeling $f$ of $G$ such
that $\{f(u),f(v)\}\neq\{0,\lambda(G)\}$ for all $uv\in E(G)$. Let $f':V(G)\to S_n$ be
a labeling defined by $f'(v)=\{f(v)+i(\lambda(G)+1):0\leq i\leq n-1\}$ for all
$v\in V(G)$. The within-layer conditions follow from $f$, and labels at the
same vertex in different layers differ by at least $\lambda(G)+1\geq3$.
For an edge $uv$, the extendability condition gives
$|f(u)-f(v)|\leq\lambda(G)-1$, so labels at its endpoints in different layers
differ by at least $2$. For vertices at distance $2$, labels in different
layers differ by at least $1$. Hence $f'$ is an $n$-fold
$(n\lambda(G)+n-1)$-$\Lb(3,2,1)$-labeling, and
$\blam^n(G)\leq n\lambda(G)+n-1$.
\end{proof}

Given a graph $G$, the \emph{diameter} of $G$, denoted $\diam(G)$, is defined by
$\diam(G)=\max\{d_G(u,v):u,v\in V(G)\}$, with distance $+\infty$ between vertices in different components. A graph $G$ is \emph{Hamiltonian} if it
contains a spanning cycle. Such a cycle is called a \emph{Hamiltonian cycle} of $G$.

\begin{lemma}\label{lem:diametertwo}
If $\diam(G)\leq2$, then $\blam^n(G)\geq n|V(G)|-1$. Moreover, the
equality holds if $G^c$ is Hamiltonian.
\end{lemma}

\begin{proof}
Let $f$ be an optimal $n$-fold $\Lb(3,2,1)$-labeling of $G$. As $\diam(G)\leq2$,
we see that $f(u)\cap f(v)=\emptyset$ for any two distinct vertices $u,v$ of $G$. Thus
$\left|\bigcup_{v\in V(G)}f(v)\right|=n|V(G)|$, and so $\blam^n(G)=\max\{a:a\in\bigcup_{v\in V(G)}f(v)\}\geq
\left|\bigcup_{v\in V(G)}f(v)\right|-1=n|V(G)|-1$.

Now, assume that $\diam(G)\leq2$ and $G^c$ is Hamiltonian. Let $|V(G)|=m$,
and let $C:v_0v_1...v_{m-1}v_0$ be a Hamiltonian cycle of $G^c$. Consider the
mapping $f:V(G)\to S_n$, defined by $f(v_i)=\{i+km:0\leq k\leq n-1\}$ for
all $i$, $0\leq i\leq m-1$. Each vertex receives labels spaced by $m\geq3$,
and distinct vertices receive disjoint sets. Any two consecutive integers
belong to consecutive vertices of $C$, including $v_{m-1}$ and $v_0$ at a
layer boundary. These vertices are nonadjacent in $G$, so adjacent vertices
have label-set distance at least $2$. Thus $f$ is an $n$-fold
$(nm-1)$-$\Lb(3,2,1)$-labeling of $G$. Therefore,
$\blam^n(G)\leq nm-1=n|V(G)|-1$, and so $\blam^n(G)=n|V(G)|-1$ if $\diam(G)\leq2$
and $G^c$ is Hamiltonian.
\end{proof}

The \emph{Petersen graph} is the simple graph whose vertices are the $2$-element
subsets of a $5$-element set and whose edges are the pairs of disjoint $2$-element
subsets. Write $ij$ for the vertex $\{i,j\}\subseteq\{1,2,3,4,5\}$.
Two distinct nonadjacent vertices intersect, and the complement of their
union is a common neighbor, so the diameter is $2$. The sequence
$12,23,13,14,24,25,35,34,45,15,12$ is a Hamiltonian cycle of the complement,
since consecutive pairs intersect. Lemma~\ref{lem:diametertwo} therefore gives

\begin{corollary}\label{cor:petersen}
$\blam^n(G)=10n-1$ if $G$ is the Petersen graph.
\end{corollary}

Given a graph $G$ and an $n$-fold $k$-$\Lb(p,q,r)$-labeling $f$ of $G$, a number
$a\in\{0,1,2,...,k\}$ is said to be a \emph{hole} corresponding to the labeling $f$ if $a\notin
\bigcup_{v\in V(G)}f(v)$. The proposition below is a direct consequence of the definition.

\begin{proposition}\label{prop:holes}
Given a graph $G$ and an $n$-fold $k$-$\Lb(p,q,r)$-labeling $f$ of $G$,
if there are $l$ holes corresponding to the labeling $f$, then $k=\left|\bigcup_{v\in V(G)}f(v)\right|+l-1$.
\end{proposition}

The ordinary labeling number of a complete graph is as follows.

\begin{proposition}\label{prop:completeordinary}
$\lambda(K_m)=2m-2$ for all $m\geq2$.
\end{proposition}

\begin{proof}
All $m$ labels are pairwise at distance at least $2$, so their increasing
order gives a span of at least $2(m-1)$. Assigning the labels
$0,2,\ldots,2m-2$ attains this bound.
\end{proof}

By Lemma~\ref{lem:stacking}, Proposition~\ref{prop:holes} and Proposition~\ref{prop:completeordinary}, we have

\begin{theorem}\label{thm:complete}
$\blam^n(K_m)=2mn-2$ for all $m\geq2$.
\end{theorem}

\begin{proof}
$\blam^n(K_m)\leq2mn-2$ follows from Lemma~\ref{lem:stacking} and Proposition~\ref{prop:completeordinary}.
Hence we only need to show that $\blam^n(K_m)\geq2mn-2$. Let $\blam^n(K_m)=k$, and
let $f$ be an $n$-fold $k$-$\Lb(3,2,1)$-labeling of $K_m$. Any two distinct
vertices of $K_m$ are adjacent, so labels at different vertices differ by
at least $2$; distinct labels at the same vertex differ by at least $3$.
Thus $\left|\bigcup_{v\in V(K_m)}f(v)\right|=mn$, and $a+1$ is a hole
whenever $a\in\bigcup_{v\in V(K_m)}f(v)-\{k\}$. Therefore, there are at least $mn-1$ holes
corresponding to the labeling $f$. By Proposition~\ref{prop:holes}, we have $\blam^n(K_m)=k\geq
mn+(mn-1)-1=2mn-2$. Hence $\blam^n(K_m)=2mn-2$ for all $m\geq2$.
\end{proof}

For vertex-disjoint graphs $G$ and $H$ (taking disjoint copies if necessary),
their \emph{join}, denoted by
$G+H$, is the graph with $V(G+H)=V(G)\cup V(H)$ and $E(G+H)=
E(G)\cup E(H)\cup\{uv:u\in V(G),v\in V(H)\}$. The \emph{complete bipartite graph}
$K_{r,s}$ is the graph defined by $K_{r,s}=\overline{K_r}+\overline{K_s}$. Griggs and Yeh \cite{griggs1992} studied the
$L(2,1)$-labeling number of complete bipartite graphs and gave the following
result.

\begin{theorem}\label{thm:bipartiteordinary}
\cite{griggs1992} $\lambda(K_{r,s})=r+s$ for all $r,s\geq1$.
\end{theorem}

\begin{proof}
All $r+s$ vertices have pairwise distance at most $2$, so they receive distinct
labels. If the span were at most $r+s-1$, the labels would be $r+s$
consecutive integers. Since both parts are nonempty, some consecutive pair of labels
would belong to different parts, contradicting the edge condition. Conversely,
assigning $0,\ldots,r-1$ to one part and $r+1,\ldots,r+s$ to the other gives
a labeling of span $r+s$.
\end{proof}

\begin{lemma}\label{lem:k12}
For the graph $K_{1,2}$ with center $u_0$, $\blam^n(K_{1,2})=5n-2$. Moreover,
if $f$ is an $n$-fold $(5n-2)$-$\Lb(3,2,1)$-labeling of $K_{1,2}$, then $0\in f(u_0)$ or $5n-2\in f(u_0)$.
\end{lemma}

\begin{proof}
The upper bound follows from Lemma~\ref{lem:stacking} and Theorem~\ref{thm:bipartiteordinary}.
It remains to prove the matching lower bound. Let $V(K_{1,2})=\{u_0,u_1,u_2\}$,
$\blam^n(K_{1,2})=k$, $f$ be an $n$-fold $k$-$\Lb(3,2,1)$-labeling of $K_{1,2}$, and let $f(u_0)=
\{b_1,b_2,...,b_n\}$, where $b_1<b_2<\cdots<b_n$. Notice that as $f(u_0)$, $f(u_1)$ and
$f(u_2)$ are pairwise disjoint, we have $|f(u_0)\cup f(u_1)\cup f(u_2)|=3n$. Let $A=
\{a:a=b_i-1\text{ or }a=b_i+1\text{ for some }i,\ 1\leq i\leq n\}$. Clearly, $|A|=2n$, and
$a\notin f(u_0)\cup f(u_1)\cup f(u_2)$ for all $a\in A$.
\unnumberedclaim{cl:k12}{ $b_1=0$ or $b_n=k$.}
Suppose, to the contrary, that $b_1\neq0$ and $b_n\neq k$. Then
each number in $A$ is a hole corresponding to $f$, and hence there are at least
$2n$ holes corresponding to the labeling $f$. However, this implies $\blam^n(K_{1,2})=
k\geq|f(u_0)\cup f(u_1)\cup f(u_2)|+|A|-1=5n-1$, a contradiction. Hence $b_1=0$,
or $b_n=k$.
\claimend

By the Claim, we know that $b_1=0$ or $b_n=k$. By Lemma~\ref{lem:reflection}, we may
assume that $b_1=0$. Let $f(u_1)=\{c_1,c_2,...,c_n\}$, where $c_1<c_2<\cdots<c_n$.
If $b_n=k$, then $n\geq2$ and all $c_j$ lie strictly between $b_1$ and
$b_n$. The $n-1$ intervals $(c_i,c_{i+1})$ contain at most $n-2$ interior
center labels, so one such interval contains no $b_j$. Since
$c_{i+1}-c_i\geq3$, both $c_i+1$ and $c_i+2$ lie in this interval and belong
to neither $f(u_0)$ nor $f(u_1)$. They cannot both belong to $f(u_2)$ because
they differ by $1$, so at least one of them is a hole $d$. Moreover,
$A$ contains no integer strictly between $c_i$ and $c_{i+1}$: a center label
outside this interval is at distance at least $2$ from its nearer endpoint.
Thus $d\notin A$, and every number in
$(A-\{-1,k+1\})\cup\{d\}$ is a hole corresponding to $f$.
On the other hand, if $b_n<k$, then all the numbers
in $A-\{-1\}$ are holes corresponding to $f$. In both cases, we have that there
are at least $2n-1$ holes corresponding to the labeling $f$. Thus, by Proposition
\ref{prop:holes}, $\blam^n(K_{1,2})=k\geq|f(u_0)\cup f(u_1)\cup f(u_2)|+(2n-1)-1=5n-2$. Therefore,
$\blam^n(K_{1,2})=5n-2$, and $0\in f(u_0)$ or $5n-2\in f(u_0)$ if $f$ is an $n$-fold $(5n-2)$-$\Lb(3,2,1)$-labeling of $K_{1,2}$.
\end{proof}

\begin{lemma}\label{lem:k1s}
Let $s\geq3$ and $n\geq2$, and let $u_0$ be the center of $K_{1,s}$. Then $\blam^n(K_{1,s})=
(s+3)n-3$. Moreover, if $f$ is an $n$-fold $((s+3)n-3)$-$\Lb(3,2,1)$-labeling of
$K_{1,s}$, then $0\in f(u_0)$ and $(s+3)n-3\in f(u_0)$.
\end{lemma}

\begin{proof}
Let $V(K_{1,s})=\{u_0,u_1,u_2,...,u_s\}$, and let $f:V(K_{1,s})\to S_n$ be a
mapping defined by
\[
f(u_i)=\left\{\begin{array}{ll}
\{ns+3j:1\leq j\leq n-1\}\cup\{0\},&\text{if }i=0,\\
\{i+js+1:0\leq j\leq n-1\},&\text{if }1\leq i\leq s.
\end{array}\right.
\]
The leaf sets partition the integers from $2$ to $ns+1$, and labels at each
leaf differ by $s\geq3$. The center labels are mutually at distance at least
$3$ and are at distance at least $2$ from every leaf label. Since $n\geq2$,
the largest label is the center label $ns+3(n-1)=(s+3)n-3$. Thus $f$ is an
$n$-fold $((s+3)n-3)$-$\Lb(3,2,1)$-labeling, giving the required upper bound.

To prove that $\blam^n(K_{1,s})\geq(s+3)n-3$, let $\blam^n(K_{1,s})=k$, $f$ be an $n$-fold
$k$-$\Lb(3,2,1)$-labeling of $K_{1,s}$, and let $f(u_0)=\{b_1,b_2,...,b_n\}$, where $b_1<b_2<
\cdots<b_n$. Notice that as $f(u_i)\cap f(u_j)=\emptyset$ for all $i,j$, $0\leq i,j\leq s$, $i\neq j$, we
have $|\bigcup_{i=0}^s f(u_i)|=(s+1)n$. Let $A=\{a:a=b_i-1\text{ or }a=b_i+1\text{ for some }
i,\ 1\leq i\leq n\}-\{-1,k+1\}$. Clearly, $|A|\geq2n-2$, and $a\notin\bigcup_{i=0}^s f(u_i)$ for all
$a\in A$. Hence all the numbers in $A$ are holes corresponding to $f$, and so there
are at least $2n-2$ holes corresponding to the labeling $f$. By Proposition~\ref{prop:holes},
we have $\blam^n(K_{1,s})=k\geq|\bigcup_{i=0}^s f(u_i)|+(2n-2)-1=(s+3)n-3$.
Equality holds only if $0\in f(u_0)$ and $k\in f(u_0)$ (since $|A|\geq2n-1$ if
$0\notin f(u_0)$ or $k\notin f(u_0)$). Hence $\blam^n(K_{1,s})=(s+3)n-3$, and $0\in f(u_0)$ and
$(s+3)n-3\in f(u_0)$ if $f$ is an $n$-fold $((s+3)n-3)$-$\Lb(3,2,1)$-labeling of $K_{1,s}$.
\end{proof}

For $n=1$, Theorem~\ref{thm:bipartiteordinary} instead gives
$\blam^1(K_{1,s})=\lambda(K_{1,s})=s+1$.

Given a graph $G$ and a vertex $v$ in $V(G)$, the \emph{open neighborhood} $N(v)$
of $v$ is the set $\{u\in V(G):uv\in E(G)\}$. The size of $N(v)$ is called the
\emph{degree} of $v$ and is denoted by $\deg(v)$. The \emph{maximum degree} of $G$, denoted by
$\Delta(G)$, is defined by $\Delta(G)=\max\{\deg(v):v\in V(G)\}$. A vertex $v$ in $V(G)$ is
called \emph{major} if $\deg(v)=\Delta(G)$. Restricting a labeling to a star
centered at a major vertex gives the following bounds.

\begin{lemma}\label{lem:degreebound}
If $G$ is a graph with maximum degree $\Delta\geq2$, then $\blam^n(G)\geq
5n-2$ when $\Delta=2$, and $\blam^n(G)\geq(\Delta+3)n-3$ when $\Delta\geq3$. Moreover, if
$\blam^n(G)=(\Delta+3)n-3$ ($\Delta=\Delta(G)\geq3$), and $f$ is an $n$-fold $((\Delta+3)n-3)$-$\Lb(3,2,1)$-labeling of $G$, then $0\in f(v)$ and $(\Delta+3)n-3\in f(v)$ for every major
vertex $v$ of $G$.
\end{lemma}

\begin{proof}
A major vertex and its $\Delta$ incident edges form a $K_{1,\Delta}$ subgraph.
For $\Delta=2$, Lemmas~\ref{lem:subgraph} and~\ref{lem:k12} give the first
bound for every $n\geq1$. For $\Delta\geq3$ and $n\geq2$, apply
Lemmas~\ref{lem:subgraph} and~\ref{lem:k1s}. If equality holds, the restriction
to every such star has the optimal span $(\Delta+3)n-3$, and
Lemma~\ref{lem:k1s} forces its center to receive both endpoint labels.
For $\Delta\geq3$ and $n=1$, Theorem~\ref{thm:bipartiteordinary} gives the stronger bound
$\blam^1(G)=\lambda(G)\geq\lambda(K_{1,\Delta})=\Delta+1$.
In this case the stated bound $(\Delta+3)n-3=\Delta$ is strict, so the
equality assertion is vacuous.
\end{proof}

For integers $a,b$ with $a\leq b$, write $[a,b]=\{a,a+1,\ldots,b\}$,
and set $[a,b]=\emptyset$ when $a>b$. For $m\geq2$, write $[a]_m$ for the
unique integer in $[0,m-1]$ congruent to $a$ modulo $m$, and define
$[a,b]_m=\{[i]_m:i\in[a,b]\}$. For a nonnegative integer $k$ and
$B\subseteq[0,k]$, we
use $A_k(B)$ to denote the set $\{i:i\in[0,k],\ |i-b|\leq1\text{ for some }b\in B\}$,
and use $\AcB{k}{B}$ to denote the complement of $A_k(B)$ relative to $[0,k]$ (that
is, $\AcB{k}{B}=[0,k]-A_k(B)$). Notice that from these definitions, if $f$ is an
$n$-fold $k$-$\Lb(3,2,1)$-labeling of $G$ and $f(u)=B$ for some $B\subseteq[0,k]$, then
$f(v)\subseteq\AcB{k}{B}$ for each neighbor $v$ of $u$ (since for all $uv$ in $E(G)$, $a\in A_k(f(u))$
implies $a\notin f(v)$). The same counting argument yields the following lemma.

\begin{lemma}\label{lem:almostdegree}
Let $G$ be a graph with $\blam^n(G)=(\Delta+3)n-2$, where $\Delta=
\Delta(G)\geq3$, and let $v$ be a major vertex of $G$. If $f$ is an $n$-fold $((\Delta+3)n-2)$-$\Lb(3,2,1)$-labeling of $G$, then $0\in f(v)$ or $(\Delta+3)n-2\in f(v)$.
\end{lemma}

\begin{proof}
Suppose, to the contrary, that $0\notin f(v)$ and $(\Delta+3)n-2\notin f(v)$. Let
$N(v)=\{u_1,u_2,...,u_\Delta\}$, $k=(\Delta+3)n-2$, and let $f(v)=\{b_1,b_2,...,b_n\}$, where
$b_1<b_2<\cdots<b_n$. Notice that as $b_1-1\geq0$, $b_n+1\leq k$, and $b_i+1<b_{i+1}-1$
for all $i$, $1\leq i\leq n-1$ (since $0\notin f(v)$, $k\notin f(v)$, and $b_{i+1}-b_i\geq3$),
we have $|A_k(f(v))|=3n$. Any two distinct neighbors of $v$ are at distance at most $2$,
so their label sets are pairwise disjoint. Since $f(u_i)\subseteq\AcB{k}{f(v)}$
for each $i$, $1\leq i\leq\Delta$, we also have $|\AcB{k}{f(v)}|\geq\Delta n$.
However, this implies $k+1=|A_k(f(v))|+|\AcB{k}{f(v)}|\geq3n+\Delta n=k+2$, a
contradiction. Hence we must have $0\in f(v)$ or $(\Delta+3)n-2\in f(v)$ if $f$ is
an $n$-fold $((\Delta+3)n-2)$-$\Lb(3,2,1)$-labeling of $G$.
\end{proof}

The endpoint restrictions above give the following strengthened bounds.

\begin{corollary}\label{cor:majorvertices}
Let $G$ be a graph with maximum degree $\Delta=\Delta(G)\geq2$.
If there exist two distinct major vertices $u,v$ of $G$ such that $d_G(u,v)\leq2$, then $\blam^n(G)\geq
(\Delta+3)n-2$. Moreover, if there exist three distinct major vertices $u_1,u_2,u_3$ of $G$ such that
$d_G(u_i,u_j)\leq2$ for $1\leq i<j\leq3$, then $\blam^n(G)\geq(\Delta+3)n-1$.
\end{corollary}

\begin{proof}
First let $\Delta\geq3$, and put $k_0=(\Delta+3)n-3$.
Lemma~\ref{lem:degreebound} gives $\blam^n(G)\geq k_0$. If equality held,
any two major vertices at distance at most $2$ would both receive $0$ and
$k_0$, contrary to the disjointness of their label sets. Hence
$\blam^n(G)\geq k_0+1$. If there are three major vertices whose pairwise distances are at most $2$
and $\blam^n(G)=k_0+1$, Lemma~\ref{lem:almostdegree} requires
each of their three pairwise disjoint label sets to contain an element of
$\{0,k_0+1\}$. This is impossible, proving the second bound.

Now let $\Delta=2$. Lemmas~\ref{lem:subgraph} and~\ref{lem:k12} give
$\blam^n(G)\geq5n-2$, which is the first bound. Suppose that there are
three major vertices whose pairwise distances are at most $2$ and that an $n$-fold
$(5n-2)$-$\Lb(3,2,1)$-labeling exists. Restricting this labeling to the
$K_{1,2}$ formed by each of these vertices and its incident edges gives an
optimal labeling of that star. Lemma~\ref{lem:k12} therefore forces each
center to receive $0$ or $5n-2$. Their three label sets are pairwise
disjoint, so this again requires three disjoint nonempty subsets of a
two-element set. The contradiction gives $\blam^n(G)\geq5n-1$.
\end{proof}

\section{\texorpdfstring{$2$-fold $\Lb(3,2,1)$-labeling numbers of complete bipartite graphs}{2-fold L-bar(3,2,1)-labeling numbers of complete bipartite graphs}}\label{sec:bipartite}

We study the $2$-fold $\Lb(3,2,1)$-labeling numbers of complete bipartite graphs
in this section. From now on, for convenience, when considering the graph
$K_{r,s}$, we always assume that
\[
\renewcommand{\arraystretch}{1.125}
\begin{array}{l}
V(K_{r,s})=\{u_i:0\leq i\leq r-1\}\cup\{v_j:0\leq j\leq s-1\},\text{ and}\\
E(K_{r,s})=\{u_iv_j:0\leq i\leq r-1,\ 0\leq j\leq s-1\}.
\end{array}
\]

\begin{lemma}\label{lem:k22}
$\blam^2(K_{2,2})=10$.
\end{lemma}

\begin{proof}
The upper bound $\blam^2(K_{2,2})\leq10$ follows from Corollary~\ref{cor:extendablebound} and Theorem~\ref{thm:bipartiteordinary}, so it remains to prove the lower bound. Let $k=\blam^2(K_{2,2})$, and let $f$ be a $2$-fold $k$-$\Lb(3,2,1)$-labeling of $K_{2,2}$. Write $U=f(u_0)\cup f(u_1)$, $V=f(v_0)\cup f(v_1)$, and $S=U\cup V$. All eight labels are distinct, and every label in $U$ differs from every label in $V$ by at least $2$. The four labels in either part have span at least $4$: if their span were at most $3$, they would be four consecutive integers, among which only the smallest and largest differ by at least $3$, leaving no admissible pair for the other vertex.

Optimality implies that $0\in S$, since otherwise subtracting $\min S$ from every label would give a labeling with a smaller maximum label. After interchanging the two parts and relabeling within them if necessary, assume that $0\in f(u_0)$ and $l=\min f(v_0)<\min f(v_1)$. If $1\in S$, then $1\in f(u_1)$ and $2\notin S$. Thus there is a hole $a\in\{1,2\}$. Also, $l\geq2$, and $a<l$, since $l=2$ forces $a=1$. The same argument applied at the smallest label in $V$ gives a hole $b\in\{l+1,l+2\}$. These candidates lie in $[0,k]$ because $\max V\geq l+4$, and $a<l<b$.

Let $l'=\max U$. If $l'<k$, then $c=l'+1$ lies in $[0,k]$ and is a hole: it exceeds every label in $U$ and is too close to $l'$ to belong to $V$. Since $l'\geq4$, we have $c>a$. Moreover, $c=b$ would imply $l'=l$ or $l'=l+1$, contradicting the separation between $U$ and $V$. Hence $a,b,c$ are distinct holes. If $l'=k$, the reverse of the argument at $0$ gives a hole $d\in\{k-1,k-2\}$. As $l+4\leq\max V\leq k-2$, we have $d\geq k-2\geq l+4>l+2\geq b>a$, so $a,b,d$ are distinct holes. In both cases, Proposition~\ref{prop:holes} gives $k\geq|S|+3-1=10$. Therefore $\blam^2(K_{2,2})=10$.
\end{proof}

\begin{lemma}\label{lem:k2s}
$\blam^2(K_{2,s})=2s+5$ for all $s\geq3$.
\end{lemma}

\begin{proof}
Let $f:V(K_{2,s})\to S_2$ be a mapping defined by $f(u_0)=\{0,2s+4\}$,
$f(u_1)=\{1,2s+5\}$, and $f(v_i)=\{i+3,i+3+s\}$ for each $i$, $0\leq i\leq
s-1$. The labels in the $v$-part are precisely the integers in $[3,2s+2]$, each used once; their separation from the labels in the $u$-part is at least $2$. Each vertex receives two labels differing by at least $s\geq3$. Thus $f$ is a $2$-fold $(2s+5)$-$\Lb(3,2,1)$-labeling of $K_{2,s}$. Hence
$\blam^2(K_{2,s})\leq2s+5$.

For the lower bound, let $k=\blam^2(K_{2,s})$, and let $f$ be a $2$-fold $k$-$\Lb(3,2,1)$-labeling of $K_{2,s}$. Write $U=f(u_0)\cup f(u_1)$, $V=\bigcup_{i=0}^{s-1}f(v_i)$, and $S=U\cup V$. All $2s+4$ labels are distinct. By Lemma~\ref{lem:reflection}, we may assume that $l=\min U<\max V=l'$: if the reverse inequality holds, replacing every label $x$ by $k-x$ gives the desired inequality. Equality is impossible because $U\cap V=\emptyset$.

Let $l''=\max U$. The four labels in $U$ have span at least $4$, by the argument in the proof of Lemma~\ref{lem:k22}; hence $l''\geq l+4$. If $l+1\in S$, it belongs to the $u$-vertex not receiving $l$, and $l+2\notin S$. Thus there is a hole $a\in\{l+1,l+2\}$, and $a<l''$. If $l<l'<l''$, the reverse argument at $l''$ gives a hole $b\in\{l''-1,l''-2\}$. The separation between the two parts implies $l'\geq l+2$ and $l''\geq l'+2$. If either equality holds, the candidate equal to $l'$ is already used and cannot be a hole. Consequently $a<l'<b$, so the two holes are distinct. If $l''<l'$, take $c=l''+1$. This label cannot occur in $U$ because it exceeds $\max U$, and it cannot occur in $V$ because it differs from $l''$ by $1$. Also, $l'\geq l''+2$, so $c\in[0,k]$, and $a<l''<c$. In both cases there are at least two distinct holes. By Proposition~\ref{prop:holes}, $k\geq|S|+2-1=2s+5$, proving the result.
\end{proof}

\begin{lemma}\label{lem:krs}
$\blam^2(K_{r,s})=2r+2s$ for all $r,s$ with $r\geq3$ and $s\geq3$.
\end{lemma}

\begin{proof}
Let $f:V(K_{r,s})\to S_2$ be a mapping defined by $f(u_i)=\{i,r+i\}$ for
each $i$, $0\leq i\leq r-1$, and $f(v_j)=\{2r+j+1,2r+s+j+1\}$ for each $j$,
$0\leq j\leq s-1$. The labels in the two parts are precisely $[0,2r-1]$ and $[2r+1,2r+2s]$, respectively, with no repetitions. Thus labels at adjacent vertices differ by at least $2$, and labels at distinct vertices in the same part are distinct. The two labels at each vertex differ by $r$ or $s$, both at least $3$. Hence $f$ is a $2$-fold $(2r+2s)$-$\Lb(3,2,1)$-labeling, and $\blam^2(K_{r,s})\leq2r+2s$.

For the lower bound, let $k=\blam^2(K_{r,s})$, and let $f$ be a $2$-fold $k$-$\Lb(3,2,1)$-labeling of $K_{r,s}$. Write $U=\bigcup_{i=0}^{r-1}f(u_i)$, $V=\bigcup_{j=0}^{s-1}f(v_j)$, and $S=U\cup V$. All labels are distinct, so $|S|=2r+2s$. Let $l=\max U$ and $l'=\min V$. If $l<l'$, then $l'\geq l+2$, so $a=l+1$ lies in $[0,k]\setminus S$. If $l'<l$, let $t=\max\{c\in V:c<l\}$ and $b=t+1$. The maximum exists because $l'\in V$ and $l'<l$, and the separation between the parts gives $t\leq l-2$. Thus $t<b<l\leq k$. The label $b$ cannot belong to $U$, since $t\in V$ and $b-t=1$, and it cannot belong to $V$, by the choice of $t$. Therefore $b$ is a hole. Since $l=l'$ is impossible, these cases are exhaustive. Proposition~\ref{prop:holes} now gives $k\geq|S|+1-1=2r+2s$, proving the result.
\end{proof}

Combining Theorem~\ref{thm:complete} and Lemmas~\ref{lem:k12}, \ref{lem:k1s}, \ref{lem:k22}, \ref{lem:k2s}, and~\ref{lem:krs}, we obtain the following result.

\begin{theorem}\label{thm:bipartite}
For $s\geq r\geq1$,
\[
\blam^2(K_{r,s})=\left\{\begin{array}{ll}
2r+2s+2,&\text{if }s=1,2,\\
2r+2s+1,&\text{if }r=1,2,\ \text{and }s\geq3,\\
2r+2s,&\text{if }r\geq3.
\end{array}\right.
\]
\end{theorem}

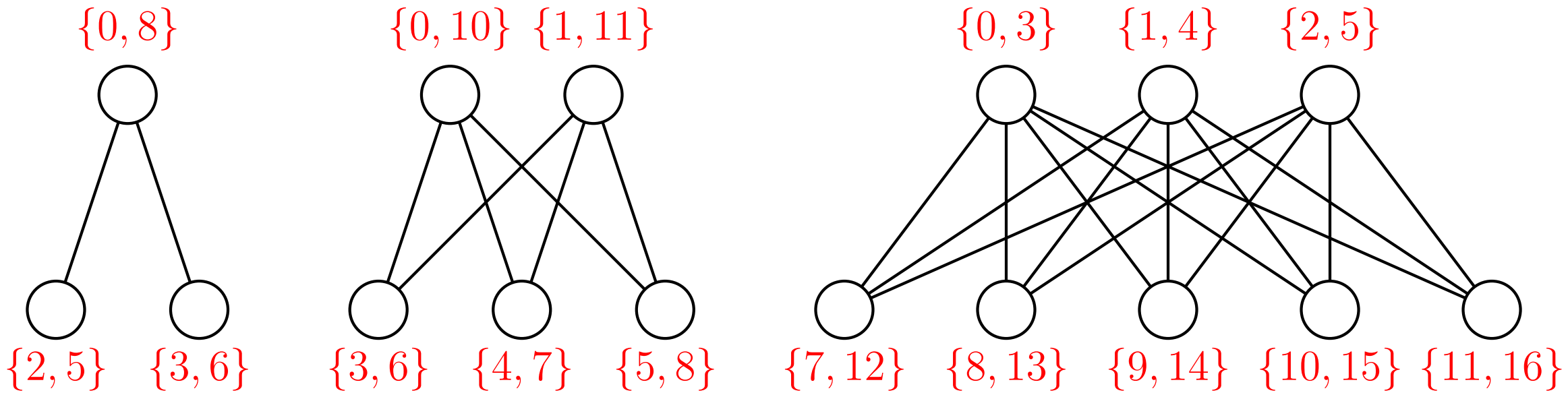
\begin{figure}[htbp]
\centering
\begin{tikzpicture}[x=1bp,y=1bp,line width=.8pt]
\coordinate (v0) at (19.527,19.527);
\coordinate (v1) at (59.377,19.527);
\coordinate (v2) at (39.452,79.303);
\coordinate (v3) at (109.191,19.527);
\coordinate (v4) at (149.041,19.527);
\coordinate (v5) at (188.892,19.527);
\coordinate (v6) at (129.116,79.303);
\coordinate (v7) at (168.966,79.303);
\coordinate (v8) at (238.705,19.527);
\coordinate (v9) at (283.705,19.527);
\coordinate (v10) at (328.705,19.527);
\coordinate (v11) at (373.705,19.527);
\coordinate (v12) at (418.705,19.527);
\coordinate (v13) at (283.705,79.303);
\coordinate (v14) at (328.705,79.303);
\coordinate (v15) at (373.705,79.303);
\draw (v2)--(v0);
\draw (v2)--(v1);
\draw (v6)--(v3);
\draw (v6)--(v4);
\draw (v6)--(v5);
\draw (v7)--(v3);
\draw (v7)--(v4);
\draw (v7)--(v5);
\draw (v13)--(v8);
\draw (v13)--(v9);
\draw (v13)--(v10);
\draw (v13)--(v11);
\draw (v13)--(v12);
\draw (v14)--(v8);
\draw (v14)--(v9);
\draw (v14)--(v10);
\draw (v14)--(v11);
\draw (v14)--(v12);
\draw (v15)--(v8);
\draw (v15)--(v9);
\draw (v15)--(v10);
\draw (v15)--(v11);
\draw (v15)--(v12);
\draw[fill=white] (v0) circle[radius=7.970bp];
\draw[fill=white] (v1) circle[radius=7.970bp];
\draw[fill=white] (v2) circle[radius=7.970bp];
\draw[fill=white] (v3) circle[radius=7.970bp];
\draw[fill=white] (v4) circle[radius=7.970bp];
\draw[fill=white] (v5) circle[radius=7.970bp];
\draw[fill=white] (v6) circle[radius=7.970bp];
\draw[fill=white] (v7) circle[radius=7.970bp];
\draw[fill=white] (v8) circle[radius=7.970bp];
\draw[fill=white] (v9) circle[radius=7.970bp];
\draw[fill=white] (v10) circle[radius=7.970bp];
\draw[fill=white] (v11) circle[radius=7.970bp];
\draw[fill=white] (v12) circle[radius=7.970bp];
\draw[fill=white] (v13) circle[radius=7.970bp];
\draw[fill=white] (v14) circle[radius=7.970bp];
\draw[fill=white] (v15) circle[radius=7.970bp];
\node[anchor=base,inner sep=0pt,outer sep=0pt,text=red] at (19.527,0.000) {$\{2,5\}$};
\node[anchor=base,inner sep=0pt,outer sep=0pt,text=red] at (59.377,0.000) {$\{3,6\}$};
\node[anchor=base,inner sep=0pt,outer sep=0pt,text=red] at (39.452,94.645) {$\{0,8\}$};
\node[anchor=base,inner sep=0pt,outer sep=0pt,text=red] at (109.191,0.000) {$\{3,6\}$};
\node[anchor=base,inner sep=0pt,outer sep=0pt,text=red] at (149.041,0.000) {$\{4,7\}$};
\node[anchor=base,inner sep=0pt,outer sep=0pt,text=red] at (188.892,0.000) {$\{5,8\}$};
\node[anchor=base,inner sep=0pt,outer sep=0pt,text=red] at (129.116,94.645) {$\{0,10\}$};
\node[anchor=base,inner sep=0pt,outer sep=0pt,text=red] at (168.966,94.645) {$\{1,11\}$};
\node[anchor=base,inner sep=0pt,outer sep=0pt,text=red] at (238.705,0.000) {$\{7,12\}$};
\node[anchor=base,inner sep=0pt,outer sep=0pt,text=red] at (283.705,0.000) {$\{8,13\}$};
\node[anchor=base,inner sep=0pt,outer sep=0pt,text=red] at (328.705,0.000) {$\{9,14\}$};
\node[anchor=base,inner sep=0pt,outer sep=0pt,text=red] at (373.705,0.000) {$\{10,15\}$};
\node[anchor=base,inner sep=0pt,outer sep=0pt,text=red] at (418.705,0.000) {$\{11,16\}$};
\node[anchor=base,inner sep=0pt,outer sep=0pt,text=red] at (283.705,94.645) {$\{0,3\}$};
\node[anchor=base,inner sep=0pt,outer sep=0pt,text=red] at (328.705,94.645) {$\{1,4\}$};
\node[anchor=base,inner sep=0pt,outer sep=0pt,text=red] at (373.705,94.645) {$\{2,5\}$};
\end{tikzpicture}
\caption{Optimal $2$-fold $\Lb(3,2,1)$-labelings of $K_{1,2}$, $K_{2,3}$, and $K_{3,5}$.}\label{fig:bipartite}
\end{figure}

Figure~\ref{fig:bipartite} illustrates optimal labelings for $K_{1,2}$, $K_{2,3}$, and $K_{3,5}$.

\section{\texorpdfstring{$2$-fold $\Lb(3,2,1)$-labeling numbers of paths and cycles}{2-fold L-bar(3,2,1)-labeling numbers of paths and cycles}}\label{sec:paths-cycles}

We study the $2$-fold $\Lb(3,2,1)$-labeling numbers of paths and cycles in this
section. From now on, for convenience, when considering the graphs $P_n$ and
$C_n$, we always assume that
\[
\renewcommand{\arraystretch}{1.125}
\begin{array}{l}
V(P_n)=V(C_n)=\{v_i:0\leq i\leq n-1\},\\
E(P_n)=\{v_iv_{i+1}:0\leq i\leq n-2\},\text{ and}\\
E(C_n)=\{v_iv_{i+1}:0\leq i\leq n-2\}\cup\{v_0v_{n-1}\}.
\end{array}
\]

\begin{lemma}\label{lem:cycleextendable}
$\lambda(C_n)=4$ for all $n\geq3$. Moreover, $C_n$ is $4$-extendable if and
only if $n\equiv0\pmod5$.
\end{lemma}

\begin{proof}
Let $f:V(C_n)\to[0,4]$ be a mapping defined by
\[
f(v_i)=\left\{\begin{array}{ll}
[2i]_6,&\text{if }i\leq n-4,\\
4,&\text{if }i=n-3\text{ and }n\equiv2\pmod3,\\
 &\text{or }i=n-1\text{ and }n\equiv0,1\pmod3,\\
1,&\text{if }i=n-2\text{ and }n\equiv1,2\pmod3,\\
3,&\text{if }i=n-1\text{ and }n\equiv2\pmod3,\\
 &\text{or }i=n-3\text{ and }n\equiv1\pmod3,\\
0,&\text{if }i=n-3\text{ and }n\equiv0\pmod3,\\
2,&\text{if }i=n-2\text{ and }n\equiv0\pmod3.
\end{array}\right.
\]
To check the construction, write $n=3t$, $3t+1$, or $3t+2$. The cyclic label sequences are, respectively, $(0,2,4)^t$, $(0,2,4)^{t-1},0,3,1,4$, and $(0,2,4)^{t-1},0,2,4,1,3$, where an exponent denotes concatenation of that many copies. In each case consecutive labels differ by at least $2$, and labels two positions apart are distinct, including across the last-to-first join. Thus $f$ is a $4$-$L(2,1)$-labeling and $\lambda(C_n)\leq4$. The vertices $v_0,v_1,v_2$ are three major vertices of degree $2$ whose pairwise distances are at most $2$. Applying Corollary~\ref{cor:majorvertices} with maximum degree $2$ and fold number $1$ gives $\lambda(C_n)\geq4$. Hence $\lambda(C_n)=4$ for all $n\geq3$.

If $n\equiv0\pmod5$, then the mapping $f':V(C_n)\to\{0,1,2,3,4\}$, defined
by $f'(v_i)=[3i]_5$ for all $i$, $0\leq i\leq n-1$, is a $4$-$L(2,1)$-labeling of
$C_n$ such that $\{f'(v_i),f'(v_{[i+1]_n})\}\neq\{0,4\}$ for all $i$, $0\leq i\leq n-1$. Hence $C_n$
is $4$-extendable if $n\equiv0\pmod5$.

Now, assume that $C_n$ is $4$-extendable for some $n$, $n\geq3$. Let $f''$ be
a $4$-$L(2,1)$-labeling of $C_n$ such that $\{f''(v_i),f''(v_{[i+1]_n})\}\neq\{0,4\}$ for all $i$,
$0\leq i\leq n-1$. Since $\lambda(C_n)=4$, the labeling $f''$ must use $0$; otherwise subtracting its smallest label would give a labeling of span at most $3$. After cyclically relabeling the vertices, assume that $f''(v_0)=0$.
\unnumberedclaim{cl:cycleperiod}{If $f''(v_i)=0$, then $f''(v_{[i+5]_n})=0$ and $f''(v_{[i+j]_n})\neq0$ for all $j$, $1\leq j\leq4$.}
Suppose $f''(v_i)=0$. As $f''$ is a $4$-$L(2,1)$-labeling
of $C_n$ and $f''(v_{[i+1]_n})\neq4$, we must have $f''(v_{[i+1]_n})=2$ or $f''(v_{[i+1]_n})=
3$. If $f''(v_{[i+1]_n})=2$, then $f''(v_{[i+2]_n})=4$, and, as $f''(v_{[i+3]_n})\neq0$, we
have $f''(v_{[i+3]_n})=1$. Thus $f''(v_{[i+4]_n})=3$, and so $f''(v_{[i+5]_n})=0$. Hence
$f''(v_{[i+5]_n})=0$ and $f''(v_{[i+j]_n})\neq0$ for all $j$, $1\leq j\leq4$ if $f''(v_{[i+1]_n})=2$. If $f''(v_{[i+1]_n})=3$, the same constraints successively force the labels $1,4,2,0$ at the next four positions, proving the claim in this case as well.
\claimend

To make the closing condition explicit, let $g_j=f''(v_{[j]_n})$ for all integers $j\geq0$. Starting with $g_0=0$, the Claim gives $g_j=0$ if and only if $j\equiv0\pmod5$. Since $g_n=g_0=0$, we must have $n\equiv0\pmod5$. Together with the preceding construction, this proves that $C_n$ is $4$-extendable if and only if $n\equiv0\pmod5$.
\end{proof}

\begin{theorem}\label{thm:cycles}
For all $n\geq3$,
\[
\blam^2(C_n)=\left\{\begin{array}{ll}
9,&\text{if }n\equiv0\pmod5,\\
10,&\text{if }n\not\equiv0\pmod5.
\end{array}\right.
\]
\end{theorem}

\begin{proof}
The three degree-$2$ vertices $v_0,v_1,v_2$ have pairwise distances at most $2$, so Corollary~\ref{cor:majorvertices} gives $\blam^2(C_n)\geq9$. Corollary~\ref{cor:extendablebound} and Lemma~\ref{lem:cycleextendable} give $\blam^2(C_n)\leq10$, with the stronger bound $\blam^2(C_n)\leq9$ when $n\equiv0\pmod5$. Hence $9\leq\blam^2(C_n)\leq10$ for all $n\geq3$, and $\blam^2(C_n)=9$ if $n\equiv0\pmod5$. We
only need to show that $\blam^2(C_n)=9$ only if $n\equiv0\pmod5$. Assume that
$\blam^2(C_n)=9$ for some $n\geq3$, and $f$ is a $2$-fold $9$-$\Lb(3,2,1)$-labeling of $C_n$. Let
$m_i=\min f(v_i)$, and let $M_i=\max f(v_i)$ for all $i$, $0\leq i\leq n-1$.
\claimlabel{cl:cycle1}{$f(v_i)\notin\{\{1,4\},\{5,8\}\}$.}
If $f(v_i)=\{1,4\}$, then $\AcB{9}{f(v_i)}=\{6,7,8,9\}$. As
$f(v_{[i-1]_n})\subseteq\AcB{9}{f(v_i)}$, $f(v_{[i+1]_n})\subseteq\AcB{9}{f(v_i)}$, and $f(v_{[i-1]_n})\cap f(v_{[i+1]_n})=\emptyset$,
either $f(v_{[i-1]_n})\subseteq\{6,7,8\}$, or $f(v_{[i+1]_n})\subseteq\{6,7,8\}$. However, this implies
that $d(f(v_{[i-1]_n}))\leq2$ or $d(f(v_{[i+1]_n}))\leq2$, a contradiction. Hence $f(v_i)\neq
\{1,4\}$. By Lemma~\ref{lem:reflection}, we also have that $f(v_i)\neq\{5,8\}$. Hence $f(v_i)\notin
\{\{1,4\},\{5,8\}\}$.
\claimend
\claimlabel{cl:cycle2}{$f(v_i)\notin\{\{0,3\},\{2,5\},\{4,7\},\{6,9\}\}$.}
If $f(v_i)=\{0,3\}$, then $\AcB{9}{f(v_i)}=\{5,6,7,8,9\}$. As
$f(v_{[i-1]_n})\subseteq\AcB{9}{f(v_i)}$, $f(v_{[i+1]_n})\subseteq\AcB{9}{f(v_i)}$, and $f(v_{[i-1]_n})\cap f(v_{[i+1]_n})=
\emptyset$, either $f(v_{[i-1]_n})\subseteq\{5,6,7,8\}$, or $f(v_{[i+1]_n})\subseteq\{5,6,7,8\}$. However, this
implies that $f(v_{[i-1]_n})=\{5,8\}$ or $f(v_{[i+1]_n})=\{5,8\}$, a contradiction ($f(v_j)\neq
\{5,8\}$ for all vertices $v_j$ by Claim~\ref{cl:cycle1}). Hence $f(v_i)\neq\{0,3\}$. By Lemma~\ref{lem:reflection},
we also have that $f(v_i)\neq\{6,9\}$.

If $f(v_i)=\{2,5\}$, then $\AcB{9}{f(v_i)}=\{0,7,8,9\}$. As $f(v_{[i-1]_n})\subseteq\AcB{9}{f(v_i)}$,
$f(v_{[i+1]_n})\subseteq\AcB{9}{f(v_i)}$, and $f(v_{[i-1]_n})\cap f(v_{[i+1]_n})=\emptyset$, either $f(v_{[i-1]_n})\subseteq
\{7,8,9\}$, or $f(v_{[i+1]_n})\subseteq\{7,8,9\}$. However, this implies that $d(f(v_{[i-1]_n}))\leq2$
or $d(f(v_{[i+1]_n}))\leq2$, a contradiction. Hence $f(v_i)\neq\{2,5\}$. By Lemma~\ref{lem:reflection},
we also have that $f(v_i)\neq\{4,7\}$.

From the argument above, we conclude that $f(v_i)\notin\{\{0,3\},\{2,5\},\{4,7\},\{6,9\}\}$.
\claimend
\claimlabel{cl:cycle3}{$f(v_i)\notin\{\{0,4\},\{1,5\},\{4,8\},\{5,9\}\}$.}
If $f(v_i)=\{0,4\}$, then $\AcB{9}{f(v_i)}=\{2,6,7,8,9\}$. As
$f(v_{[i-1]_n})\subseteq\AcB{9}{f(v_i)}$, $f(v_{[i+1]_n})\subseteq\AcB{9}{f(v_i)}$, and $f(v_{[i-1]_n})\cap f(v_{[i+1]_n})=\emptyset$,
either $f(v_{[i-1]_n})\subseteq\{6,7,8,9\}$, or $f(v_{[i+1]_n})\subseteq\{6,7,8,9\}$. However, this implies that $f(v_{[i-1]_n})=\{6,9\}$ or $f(v_{[i+1]_n})=\{6,9\}$, a contradiction ($f(v_j)\neq
\{6,9\}$ for all vertices $v_j$ by Claim~\ref{cl:cycle2}). Hence $f(v_i)\neq\{0,4\}$. By Lemma~\ref{lem:reflection},
we also have that $f(v_i)\neq\{5,9\}$.

If $f(v_i)=\{1,5\}$, then $\AcB{9}{f(v_i)}=\{3,7,8,9\}$. As $f(v_{[i-1]_n})\subseteq\AcB{9}{f(v_i)}$,
$f(v_{[i+1]_n})\subseteq\AcB{9}{f(v_i)}$, and $f(v_{[i-1]_n})\cap f(v_{[i+1]_n})=\emptyset$, either $f(v_{[i-1]_n})\subseteq
\{7,8,9\}$, or $f(v_{[i+1]_n})\subseteq\{7,8,9\}$. However, this implies that $d(f(v_{[i-1]_n}))\leq2$
or $d(f(v_{[i+1]_n}))\leq2$, a contradiction. Hence $f(v_i)\neq\{1,5\}$. By Lemma~\ref{lem:reflection},
we also have that $f(v_i)\neq\{4,8\}$.

From the argument above, we conclude that $f(v_i)\notin\{\{0,4\},\{1,5\},\{4,8\},
\{5,9\}\}$.
\claimend
\claimlabel{cl:cycle4}{$f(v_i)\notin\{\{0,7\},\{2,9\}\}$.}
If $f(v_i)=\{0,7\}$, then $\AcB{9}{f(v_i)}=\{2,3,4,5,9\}$. As
$f(v_{[i-1]_n})\subseteq\AcB{9}{f(v_i)}$, $f(v_{[i+1]_n})\subseteq\AcB{9}{f(v_i)}$, and $f(v_{[i-1]_n})\cap f(v_{[i+1]_n})=\emptyset$,
either $f(v_{[i-1]_n})\subseteq\{2,3,4,5\}$, or $f(v_{[i+1]_n})\subseteq\{2,3,4,5\}$. However, this implies that either $f(v_{[i-1]_n})=\{2,5\}$, or $f(v_{[i+1]_n})=\{2,5\}$, a contradiction
($f(v_j)\neq\{2,5\}$ for all vertices $v_j$ by Claim~\ref{cl:cycle2}). Hence $f(v_i)\neq\{0,7\}$. By
Lemma~\ref{lem:reflection}, we also have that $f(v_i)\neq\{2,9\}$. Hence $f(v_i)\notin\{\{0,7\},\{2,9\}\}$.
\claimend
\claimlabel{cl:cycle5}{$m_i\leq4$ and $M_i\geq5$ for all $i$, $0\leq i\leq n-1$.}
Since $m_i\geq5$ implies $f(v_i)=\{5,8\}$, $\{5,9\}$ or $\{6,9\}$, by
Claim~\ref{cl:cycle1}, Claim~\ref{cl:cycle2} and Claim~\ref{cl:cycle3}, we conclude that $m_i\leq4$ for all $i$, $0\leq i\leq n-1$.
From this, by Lemma~\ref{lem:reflection}, we also have that $M_i\geq5$ for all $i$, $0\leq i\leq n-1$.
\claimend

Now, let $f':V(C_n)\to\{0,1,2,3,4\}$ be the mapping defined by $f'(v_i)=M_i-5$ for all $i$, $0\leq i\leq n-1$. Claim~\ref{cl:cycle5} ensures that $f'$ takes values in $\{0,1,2,3,4\}$. The separation conditions for $f$ apply in particular to the maximum labels at distinct vertices, so $f'$ is a $4$-$L(2,1)$-labeling of $C_n$.
\claimlabel{cl:cycle6}{$\{f'(v_i),f'(v_{[i+1]_n})\}\neq\{0,4\}$ for all $i$, $0\leq i\leq n-1$.}
Suppose, to the contrary, $\{f'(v_i),f'(v_{[i+1]_n})\}=\{0,4\}$ for
some $i$, $0\leq i\leq n-1$. Reversing the cyclic order if necessary, assume that $f'(v_i)=0$
and $f'(v_{[i+1]_n})=4$. By the definition of $f'$, we have $M_i=5$ and $M_{[i+1]_n}=9$.
As $f(v_i)\neq\{1,5\}$ and $f(v_i)\neq\{2,5\}$ (by Claim~\ref{cl:cycle2} and Claim~\ref{cl:cycle3}), we must
have $f(v_i)=\{0,5\}$. As $f(v_{[i+1]_n})\subseteq\AcB{9}{f(v_i)}=\{2,3,7,8,9\}$, $9\in f(v_{[i+1]_n})$
and $f(v_{[i+1]_n})\neq\{2,9\}$ (by Claim~\ref{cl:cycle4}), we have $f(v_{[i+1]_n})=\{3,9\}$. Thus, as
$f(v_{[i+2]_n})\subseteq\AcB{9}{f(v_{[i+1]_n})}\setminus f(v_i)=\{1,6,7\}$, we must have $f(v_{[i+2]_n})=\{1,6\}$
or $f(v_{[i+2]_n})=\{1,7\}$.

Now, if $f(v_{[i+2]_n})=\{1,7\}$, then $f(v_{[i+3]_n})\subseteq\AcB{9}{f(v_{[i+2]_n})}\setminus f(v_{[i+1]_n})=
\{4,5\}$, which implies $d(f(v_{[i+3]_n}))\leq1$, a contradiction. Hence $f(v_{[i+2]_n})\neq
\{1,7\}$, and so $f(v_{[i+2]_n})=\{1,6\}$. In this case, as $f(v_{[i+3]_n})\subseteq\AcB{9}{f(v_{[i+2]_n})}\setminus
f(v_{[i+1]_n})=\{4,8\}$, we must have $f(v_{[i+3]_n})=\{4,8\}$. This contradicts Claim~\ref{cl:cycle3}, so $\{f'(v_i),f'(v_{[i+1]_n})\}\neq\{0,4\}$ for all $i$, $0\leq i\leq
n-1$.
\claimend

By Claim~\ref{cl:cycle6}, $C_n$ is $4$-extendable if $\blam^2(C_n)=9$. Hence by Lemma~\ref{lem:cycleextendable},
$\blam^2(C_n)=9$ only if $n\equiv0\pmod5$. Therefore, $\blam^2(C_n)=9$ if $n\equiv0\pmod5$,
and $\blam^2(C_n)=10$ if $n\not\equiv0\pmod5$.
\end{proof}

\begin{figure}[htbp]
\centering
\begin{tikzpicture}[x=1bp,y=1bp,line width=.8pt]
\coordinate (v0) at (19.527,19.526);
\coordinate (v1) at (59.377,19.526);
\coordinate (v2) at (99.228,19.526);
\coordinate (v3) at (139.078,19.526);
\coordinate (v4) at (178.929,19.526);
\coordinate (v5) at (218.779,19.526);
\coordinate (v6) at (258.630,19.526);
\coordinate (v7) at (298.481,19.526);
\coordinate (v8) at (338.331,19.526);
\coordinate (v9) at (378.182,19.526);
\draw (v0)--(v1);
\draw (v1)--(v2);
\draw (v2)--(v3);
\draw (v3)--(v4);
\draw (v4)--(v5);
\draw (v5)--(v6);
\draw (v6)--(v7);
\draw (v7)--(v8);
\draw (v8)--(v9);
\draw (19.527,19.526)--(19.527,27.496) arc[start angle=180,end angle=90,radius=13.948bp]--(364.234,41.444) arc[start angle=90,end angle=0,radius=13.948bp]--(378.182,19.526);
\draw[fill=white] (v0) circle[radius=7.970bp];
\draw[fill=white] (v1) circle[radius=7.970bp];
\draw[fill=white] (v2) circle[radius=7.970bp];
\draw[fill=white] (v3) circle[radius=7.970bp];
\draw[fill=white] (v4) circle[radius=7.970bp];
\draw[fill=white] (v5) circle[radius=7.970bp];
\draw[fill=white] (v6) circle[radius=7.970bp];
\draw[fill=white] (v7) circle[radius=7.970bp];
\draw[fill=white] (v8) circle[radius=7.970bp];
\draw[fill=white] (v9) circle[radius=7.970bp];
\node[anchor=base west,inner sep=0pt,outer sep=0pt,text=red] at (5.978,0.000) {$\{0,5\}$};
\node[anchor=base west,inner sep=0pt,outer sep=0pt,text=red] at (45.834,0.000) {$\{3,8\}$};
\node[anchor=base west,inner sep=0pt,outer sep=0pt,text=red] at (85.685,0.000) {$\{1,6\}$};
\node[anchor=base west,inner sep=0pt,outer sep=0pt,text=red] at (125.535,0.000) {$\{4,9\}$};
\node[anchor=base west,inner sep=0pt,outer sep=0pt,text=red] at (165.386,0.000) {$\{2,7\}$};
\node[anchor=base west,inner sep=0pt,outer sep=0pt,text=red] at (205.225,0.000) {$\{0,5\}$};
\node[anchor=base west,inner sep=0pt,outer sep=0pt,text=red] at (245.087,0.000) {$\{3,8\}$};
\node[anchor=base west,inner sep=0pt,outer sep=0pt,text=red] at (284.926,0.000) {$\{1,6\}$};
\node[anchor=base west,inner sep=0pt,outer sep=0pt,text=red] at (324.788,0.000) {$\{4,9\}$};
\node[anchor=base west,inner sep=0pt,outer sep=0pt,text=red] at (364.638,0.000) {$\{2,7\}$};
\end{tikzpicture}
\caption{An optimal $2$-fold $\Lb(3,2,1)$-labeling of $C_{10}$.}\label{fig:cycle10}
\end{figure}
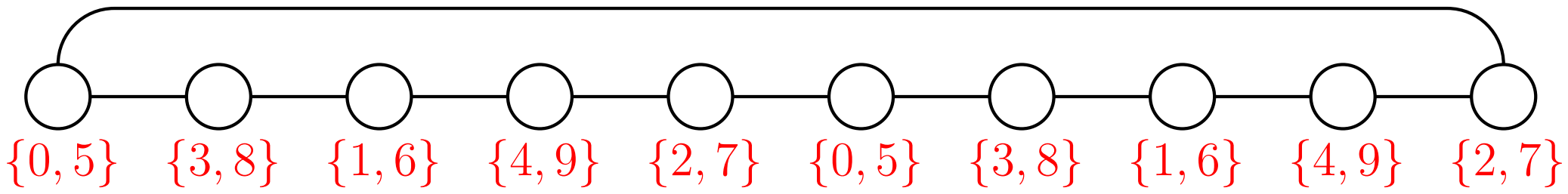

Figure~\ref{fig:cycle10} illustrates an optimal labeling of $C_{10}$ with span $9$.

The following classical result for paths is attributed to Yeh~\cite{yeh1990}. We include a short proof for completeness.

\begin{theorem}\label{thm:pathordinary}
$\lambda(P_3)=\lambda(P_4)=3$, and $\lambda(P_n)=4$ for all $n\geq5$.
\end{theorem}

\begin{proof}
The labels $2,0,3,1$ along $P_4$ give an $L(2,1)$-labeling of span $3$. On the other hand, $P_3$ cannot be labeled in $[0,2]$: a center labeled $1$ has no admissible neighbor label, while a center labeled $0$ or $2$ has only one admissible neighbor label, contradicting the requirement that its two neighbors have distinct labels. Therefore $\lambda(P_3)=\lambda(P_4)=3$. In a labeling with labels in $[0,3]$, a degree-$2$ vertex cannot receive $1$ or $2$, because both of its neighbors would be forced to receive the same label. For $n\geq5$, the three internal vertices $v_1,v_2,v_3$ have pairwise distances at most $2$, so they need three distinct labels, which cannot all lie in $\{0,3\}$. Hence $\lambda(P_n)\geq4$. Repeating the sequence $0,2,4$ along the path gives the matching upper bound.
\end{proof}

Theorem~\ref{thm:pathordinary} yields the following values.

\begin{lemma}\label{lem:p3p4}
$\blam^2(P_3)=\blam^2(P_4)=8$.
\end{lemma}

\begin{proof}
By Lemma~\ref{lem:subgraph}, Corollary~\ref{cor:extendablebound}, Lemma~\ref{lem:degreebound} and Theorem~\ref{thm:pathordinary}, we
have $8\leq\blam^2(P_3)\leq\blam^2(P_4)\leq8$. Hence $\blam^2(P_3)=\blam^2(P_4)=8$.
\end{proof}

\begin{theorem}\label{thm:paths}
For all $n\geq2$,
\[
\blam^2(P_n)=\left\{\begin{array}{ll}
6,&\text{if }n=2,\\
8,&\text{if }n=3,4,\\
9,&\text{if }n\geq5.
\end{array}\right.
\]
\end{theorem}

\begin{proof}
$\blam^2(P_2)=6$ and $\blam^2(P_3)=\blam^2(P_4)=8$ follow from Theorem~\ref{thm:complete} and
Lemma~\ref{lem:p3p4}. For $n\geq5$, let $k=5\left\lceil\frac{n}{5}\right\rceil$. Since $P_n$ is a subgraph of $C_k$ and $k\equiv0\pmod5$, Lemma~\ref{lem:subgraph} and Theorem~\ref{thm:cycles} give $\blam^2(P_n)\leq\blam^2(C_k)=9$. The vertices $v_1,v_2,v_3$ are three major vertices of degree $2$ whose pairwise distances are at most $2$, so Corollary~\ref{cor:majorvertices} gives $\blam^2(P_n)\geq9$. Hence $\blam^2(P_n)=9$ if
$n\geq5$.
\end{proof}

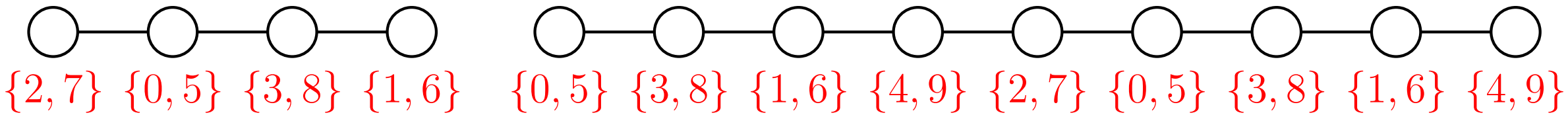
\begin{figure}[htbp]
\centering
\begin{tikzpicture}[x=1bp,y=1bp,line width=.8pt]
\coordinate (v0) at (0.000,19.925);
\coordinate (v1) at (34.000,19.925);
\coordinate (v2) at (68.000,19.925);
\coordinate (v3) at (102.000,19.925);
\coordinate (v4) at (144.000,19.925);
\coordinate (v5) at (178.000,19.925);
\coordinate (v6) at (212.000,19.925);
\coordinate (v7) at (246.000,19.925);
\coordinate (v8) at (280.000,19.925);
\coordinate (v9) at (314.000,19.925);
\coordinate (v10) at (348.000,19.925);
\coordinate (v11) at (382.000,19.925);
\coordinate (v12) at (416.000,19.925);
\draw (v0)--(v1);
\draw (v1)--(v2);
\draw (v2)--(v3);
\draw (v4)--(v5);
\draw (v5)--(v6);
\draw (v6)--(v7);
\draw (v7)--(v8);
\draw (v8)--(v9);
\draw (v9)--(v10);
\draw (v10)--(v11);
\draw (v11)--(v12);
\draw[fill=white] (v0) circle[radius=6.974bp];
\draw[fill=white] (v1) circle[radius=6.974bp];
\draw[fill=white] (v2) circle[radius=6.974bp];
\draw[fill=white] (v3) circle[radius=6.974bp];
\draw[fill=white] (v4) circle[radius=6.974bp];
\draw[fill=white] (v5) circle[radius=6.974bp];
\draw[fill=white] (v6) circle[radius=6.974bp];
\draw[fill=white] (v7) circle[radius=6.974bp];
\draw[fill=white] (v8) circle[radius=6.974bp];
\draw[fill=white] (v9) circle[radius=6.974bp];
\draw[fill=white] (v10) circle[radius=6.974bp];
\draw[fill=white] (v11) circle[radius=6.974bp];
\draw[fill=white] (v12) circle[radius=6.974bp];
\node[anchor=base,inner sep=0pt,outer sep=0pt,text=red] at (0.000,0.000) {$\{2,7\}$};
\node[anchor=base,inner sep=0pt,outer sep=0pt,text=red] at (34.000,0.000) {$\{0,5\}$};
\node[anchor=base,inner sep=0pt,outer sep=0pt,text=red] at (68.000,0.000) {$\{3,8\}$};
\node[anchor=base,inner sep=0pt,outer sep=0pt,text=red] at (102.000,0.000) {$\{1,6\}$};
\node[anchor=base,inner sep=0pt,outer sep=0pt,text=red] at (144.000,0.000) {$\{0,5\}$};
\node[anchor=base,inner sep=0pt,outer sep=0pt,text=red] at (178.000,0.000) {$\{3,8\}$};
\node[anchor=base,inner sep=0pt,outer sep=0pt,text=red] at (212.000,0.000) {$\{1,6\}$};
\node[anchor=base,inner sep=0pt,outer sep=0pt,text=red] at (246.000,0.000) {$\{4,9\}$};
\node[anchor=base,inner sep=0pt,outer sep=0pt,text=red] at (280.000,0.000) {$\{2,7\}$};
\node[anchor=base,inner sep=0pt,outer sep=0pt,text=red] at (314.000,0.000) {$\{0,5\}$};
\node[anchor=base,inner sep=0pt,outer sep=0pt,text=red] at (348.000,0.000) {$\{3,8\}$};
\node[anchor=base,inner sep=0pt,outer sep=0pt,text=red] at (382.000,0.000) {$\{1,6\}$};
\node[anchor=base,inner sep=0pt,outer sep=0pt,text=red] at (416.000,0.000) {$\{4,9\}$};
\end{tikzpicture}
\caption{Optimal $2$-fold $\Lb(3,2,1)$-labelings of $P_4$ and $P_9$.}\label{fig:paths}
\end{figure}

Figure~\ref{fig:paths} illustrates optimal labelings of $P_4$ and $P_9$ with spans $8$ and $9$, respectively.

\section{\texorpdfstring{$2$-fold $\Lb(3,2,1)$-labeling number of grids}{2-fold L-bar(3,2,1)-labeling number of grids}}\label{sec:grids}

Given two graphs $G$ and $H$, their \emph{Cartesian product} $G\cp H$ has vertex
set $V(G)\times V(H)$. Two distinct vertices $(u_1,v_1)$ and $(u_2,v_2)$ are
adjacent if either $u_1=u_2$ and $v_1v_2\in E(H)$, or $v_1=v_2$ and
$u_1u_2\in E(G)$. A product $P_m\cp P_n$ is called a \emph{grid}. In this section
we consider grids and the related products $C_m\cp P_n$ and $C_m\cp C_n$.
We use the coordinate set
\[
X_{m,n}=\{(i,j)\in\mathbb Z^2:0\leq i\leq m-1,\ 0\leq j\leq n-1\}
\]
for the vertices of each product, with $m\geq3$ whenever $C_m$ occurs and
$n\geq3$ whenever $C_n$ occurs. The edge sets are
\[
\begin{aligned}
E(P_m\cp P_n)
  ={}&\{(i,j)(i+1,j):0\leq i<m-1,\ 0\leq j<n\}\\
  &{}\cup\{(i,j)(i,j+1):0\leq i<m,\ 0\leq j<n-1\},\\
E(C_m\cp P_n)
  ={}&E(P_m\cp P_n)\cup\{(0,j)(m-1,j):0\leq j\leq n-1\},\\
E(C_m\cp C_n)
  ={}&E(C_m\cp P_n)\cup\{(i,0)(i,n-1):0\leq i\leq m-1\}.
\end{aligned}
\]

\begin{lemma}\label{lem:ladderextendable}
$C_m\cp P_2$ is $5$-extendable if $m\equiv0\pmod3$.
\end{lemma}

\begin{proof}
Assume that $m\equiv0\pmod3$. The vertices $(0,0)$, $(1,0)$ and $(0,1)$ have
degree $3$ and are pairwise at distance at most $2$. Corollary~\ref{cor:majorvertices},
with fold number $1$, gives $\lambda(C_m\cp P_2)\geq5$. Define
$f:V(C_m\cp P_2)\to[0,5]$ by $f(i,j)=(2i+3j)\bmod6$. Since $2m\equiv0\pmod6$,
this formula respects the cyclic coordinate. Across an edge the residue changes
by $\pm2$ or $3$, so the difference between the representatives is $2$, $3$ or
$4$. For two distinct vertices at distance $2$, a two-edge walk changes the
residue by $\pm4$ or $\pm2\pm3$, all nonzero modulo $6$; a walk that reverses
its first edge returns to its starting vertex and is irrelevant. Thus $f$ is a
$5$-$L(2,1)$-labeling. No edge has labels $0$ and $5$, because an edge cannot
have label difference $5$. Hence $\lambda(C_m\cp P_2)=5$ and $C_m\cp P_2$ is
$5$-extendable.
\end{proof}

\begin{theorem}\label{thm:cyclicladder}
$\blam^2(C_m\cp P_2)=11$ if $m\equiv0\pmod3$.
\end{theorem}

\begin{proof}
Corollary~\ref{cor:extendablebound} and Lemma~\ref{lem:ladderextendable} give
$\blam^2(C_m\cp P_2)\leq11$. The vertices $(0,0)$, $(1,0)$ and $(0,1)$ have
degree $3$ and are pairwise at distance at most $2$, so
Corollary~\ref{cor:majorvertices}, with fold number $2$, gives the matching lower
bound $11$.
\end{proof}

\begin{lemma}\label{lem:torusextendable}
$C_m\cp C_n$ is $6$-extendable if $m,n\equiv0\pmod7$.
\end{lemma}

\begin{proof}
Assume that $m,n\equiv0\pmod7$. The vertices $(0,0)$, $(1,0)$ and $(0,1)$ have
degree $4$ and are pairwise at distance at most $2$. Corollary~\ref{cor:majorvertices},
with fold number $1$, gives $\lambda(C_m\cp C_n)\geq6$. Define
$f:V(C_m\cp C_n)\to[0,6]$ by $f(i,j)=(2i+3j)\bmod7$. The congruences
$2m\equiv3n\equiv0\pmod7$ ensure that the formula respects both cyclic
coordinates. Across an edge the residue changes by $\pm2$ or $\pm3$, so the
difference between representatives belongs to $\{2,3,4,5\}$. For distinct
vertices at distance $2$, the possible residue changes along a two-edge walk
are $\pm4$, $\pm6$ and $\pm2\pm3$, all nonzero modulo $7$. Consequently $f$
is a $6$-$L(2,1)$-labeling, and no edge has labels $0$ and $6$. This proves that
$\lambda(C_m\cp C_n)=6$ and that $C_m\cp C_n$ is $6$-extendable.
\end{proof}

\begin{theorem}\label{thm:torus}
$\blam^2(C_m\cp C_n)=13$ if $m,n\equiv0\pmod7$.
\end{theorem}

\begin{proof}
Corollary~\ref{cor:extendablebound} and Lemma~\ref{lem:torusextendable} give
$\blam^2(C_m\cp C_n)\leq13$. The vertices $(0,0)$, $(1,0)$ and $(0,1)$ have
degree $4$ and are pairwise at distance at most $2$, so
Corollary~\ref{cor:majorvertices}, with fold number $2$, gives
$\blam^2(C_m\cp C_n)\geq13$.
\end{proof}

\begin{theorem}\label{thm:cylinder}
$\blam^2(C_m\cp P_n)=13$ if $m\equiv0\pmod7$ and $n\geq3$.
\end{theorem}

\begin{proof}
Let $k=7\lceil n/7\rceil$. Since $k\geq n$, the graph $C_m\cp P_n$ is a subgraph
of $C_m\cp C_k$. Lemma~\ref{lem:subgraph} and Theorem~\ref{thm:torus} therefore give
$\blam^2(C_m\cp P_n)\leq13$. Since $n\geq3$, the vertices $(0,1)$, $(1,1)$ and
$(2,1)$ have degree $4$ and are pairwise at distance at most $2$.
Corollary~\ref{cor:majorvertices} gives the matching lower bound $13$.
\end{proof}

\begin{lemma}\label{lem:grid32}
$\blam^2(P_3\cp P_2)=11$.
\end{lemma}

\begin{proof}
Since $P_3\cp P_2$ is a subgraph of $C_3\cp P_2$, by Lemma~\ref{lem:subgraph}, Corollary~\ref{cor:majorvertices}
and Theorem~\ref{thm:cyclicladder}, we have $10\leq\blam^2(P_3\cp P_2)\leq11$; for the lower
bound, the two degree-$3$ vertices $(1,0)$ and $(1,1)$ are adjacent. Hence we only need to show
that $\blam^2(P_3\cp P_2)\neq10$. Suppose, to the contrary, $\blam^2(P_3\cp P_2)=10$, and $f$ is
a $2$-fold $10$-$\Lb(3,2,1)$-labeling of $P_3\cp P_2$. By Lemma~\ref{lem:almostdegree}, either $0\in f(1,0)$
and $10\in f(1,1)$, or $10\in f(1,0)$ and $0\in f(1,1)$. Without loss of generality,
we assume that $0\in f(1,0)$ and $10\in f(1,1)$.
\claimlabel{cl:grid321}{$f(i,j)\neq\{5,8\}$ for all $(i,j)\in\{(0,0),(0,1),(2,0),(2,1)\}$.}
If $f(0,0)=\{5,8\}$, then $\AcB{10}{f(0,0)}=\{0,1,2,3,10\}$. As
$f(0,1)\subseteq\AcB{10}{f(0,0)}$, and $f(0,1)\cap\{0,10\}=\emptyset$ (since $0\in f(1,0)$ and $10\in
f(1,1)$), we have $f(0,1)\subseteq\{1,2,3\}$. However, this implies that $d(f(0,1))\leq2$,
a contradiction. Hence $f(0,0)\neq\{5,8\}$. By a similar argument, we also have
$f(0,1)\neq\{5,8\}$, $f(2,0)\neq\{5,8\}$ and $f(2,1)\neq\{5,8\}$. Hence $f(i,j)\neq\{5,8\}$
for all $(i,j)\in\{(0,0),(0,1),(2,0),(2,1)\}$.
\claimend
\claimlabel{cl:grid322}{$f(0,1)\notin\{\{4,7\},\{4,8\}\}$ and $f(2,1)\notin\{\{4,7\},\{4,8\}\}$.}
If $f(0,1)=\{4,7\}$, then $\AcB{10}{f(0,1)}=\{0,1,2,9,10\}$.
As $f(0,0)\subseteq\AcB{10}{f(0,1)}$, and $f(0,0)\cap\{0,1,10\}=\emptyset$, we must have $f(0,0)=
\{2,9\}$. However, in this case, as $f(1,1)\subseteq\AcB{10}{f(0,1)}=\{0,1,2,9,10\}$ and
$f(1,1)\cap\{0,1,2,9\}=\emptyset$ (since $f(0,0)=\{2,9\}$ and $0\in f(1,0)$), we conclude
that $f(1,1)\subseteq\{10\}$, a contradiction. Hence $f(0,1)\neq\{4,7\}$.

If $f(0,1)=\{4,8\}$, then $\AcB{10}{f(0,1)}=\{0,1,2,6,10\}$. As $f(0,0)\subseteq
\AcB{10}{f(0,1)}$, and $f(0,0)\cap\{0,1,10\}=\emptyset$, we must have $f(0,0)=\{2,6\}$.
However, in this case, as $f(1,0)\subseteq\AcB{10}{f(0,0)}=\{0,4,8,9,10\}$ and $f(1,0)\cap
\{4,8,9,10\}=\emptyset$ (since $f(0,1)=\{4,8\}$ and $10\in f(1,1)$), we conclude that
$f(1,0)\subseteq\{0\}$, a contradiction. Hence $f(0,1)\neq\{4,8\}$.

From the argument above, we conclude that $f(0,1)\notin\{\{4,7\},\{4,8\}\}$.
By a similar argument, we also have $f(2,1)\notin\{\{4,7\},\{4,8\}\}$.
\claimend
\claimlabel{cl:grid323}{$2\notin f(0,0)$, $2\notin f(1,1)$ and $2\notin f(2,0)$.}
If $2\in f(0,0)$, then $\AcB{10}{f(0,0)}\subseteq[0,10]-\{1,2,3\}$,
as $f(0,1)\subseteq\AcB{10}{f(0,0)}$, and $f(0,1)\cap\{0,9,10\}=\emptyset$ (since $0\in f(1,0)$ and
$10\in f(1,1)$), we have $f(0,1)\subseteq\{4,5,6,7,8\}$. However, this implies that
$f(0,1)\in\{\{5,8\},\{4,7\},\{4,8\}\}$, contradicting Claim~\ref{cl:grid321} or Claim
\ref{cl:grid322}. Hence $2\notin f(0,0)$. If $2\in f(1,1)$, the same restrictions on
$f(0,1)$ give the same contradiction. If $2\in f(2,0)$, applying the argument
to $f(2,1)$ again gives a contradiction. This proves the claim.
\claimend
\claimlabel{cl:grid324}{$f(1,0)=\{0,3\}$.}
Suppose, to the contrary, $f(1,0)=\{0,a\}$ for some
$a$, $4\leq a\leq8$ (as $10\in f(1,1)$, we must have $a\leq8$). Since $f(0,0)$, $f(1,1)$
and $f(2,0)$ are pairwise disjoint subsets of $\AcB{10}{f(1,0)}$ and $|\AcB{10}{f(1,0)}|=
6=|f(0,0)|+|f(1,1)|+|f(2,0)|$, every element $b$ in $\AcB{10}{f(1,0)}$ belongs
to $f(0,0)\cup f(1,1)\cup f(2,0)$. Thus, as $2\in\AcB{10}{f(1,0)}$ (as $f(1,0)=\{0,a\}$
and $a\geq4$), we must have $2\in f(0,0)\cup f(1,1)\cup f(2,0)$, contradicting
Claim~\ref{cl:grid323}. Thus $a\leq3$, and the dispersion condition gives $a=3$.
\claimend

By Claim~\ref{cl:grid324} and its proof,
\[
f(0,0)\cup f(1,1)\cup f(2,0)=\AcB{10}{f(1,0)}=[5,10].
\]
The three sets form a partition into pairs whose entries differ by at least
$3$. Each pair therefore contains one element of $[5,7]$ and one of $[8,10]$.
The element $7$ must be paired with $10$, after which $6$ must be paired with
$9$ and $5$ with $8$. Since $10\in f(1,1)$, we obtain $f(1,1)=\{7,10\}$ and
one of the two corner sets is $\{5,8\}$, contradicting Claim~\ref{cl:grid321}.
Hence $\blam^2(P_3\cp P_2)=11$.
\end{proof}

\begin{lemma}\label{lem:grid33}
$\blam^2(P_3\cp P_3)\geq12$.
\end{lemma}

\begin{proof}
By Lemma~\ref{lem:degreebound}, we know that $\blam^2(P_3\cp P_3)\geq11$. Hence, to prove this
lemma, we only need to show that $\blam^2(P_3\cp P_3)\neq11$. Suppose, to the contrary, $\blam^2(P_3\cp P_3)=11$, and $f$ is a $2$-fold $11$-$\Lb(3,2,1)$-labeling of $P_3\cp P_3$. Since
$(1,1)$ is a major vertex of $P_3\cp P_3$, by Lemma~\ref{lem:degreebound}, we have $f(1,1)=\{0,11\}$.
As $f(i,j)\subseteq\AcB{11}{f(1,1)}=[2,9]$ for every vertex $(i,j)$ in $N((1,1))$, and
$f(i,j)\cap f(i',j')=\emptyset$ for distinct vertices $(i,j),(i',j')$ in $N((1,1))$, we
must have
\[
f(0,1)\cup f(1,0)\cup f(2,1)\cup f(1,2)=[2,9].
\]
By rotating the grid, we may assume that $2\in f(1,0)$.
\claimlabel{cl:grid331}{Neither $f(0,0)$ nor $f(2,0)$ belongs to $\{\{6,9\},\{7,10\},\{6,10\}\}$.}
First observe that
\[
\begin{aligned}
\AcB{11}{\{6,9\}}&=\{0,1,2,3,4,11\},\\
\AcB{11}{\{7,10\}}&=\{0,1,2,3,4,5\}.
\end{aligned}
\]
If $f(0,0)$ is one of these two pairs, then $f(0,1)$ is contained in its
corresponding complement. Since $f(1,1)=\{0,11\}$ and $2\in f(1,0)$, the set
$f(0,1)$ also avoids $\{0,1,2,11\}$. It follows that
$f(0,1)\subseteq\{3,4,5\}$, contradicting $d(f(0,1))\geq3$.

If $f(0,0)=\{6,10\}$, then $\AcB{11}{f(0,0)}=\{0,1,2,3,4,8\}$. As $f(1,0)\subseteq
\AcB{11}{f(0,0)}$, and $f(1,0)\cap\{0,1,3,4\}=\emptyset$ (since $0\in f(1,1)$,
$2\in f(1,0)$ and $d(f(1,0))\geq3$), we must have $f(1,0)=\{2,8\}$. As $f(0,1)\subseteq\AcB{11}{f(0,0)}$, and
$f(0,1)\cap\{0,1,2,8\}=\emptyset$ (since $0\in f(1,1)$ and $f(1,0)=\{2,8\}$), we have
$f(0,1)\subseteq\{3,4\}$. However, this implies that $d(f(0,1))\leq2$, a contradiction.
Hence $f(0,0)\neq\{6,10\}$.

From the argument above, we have $f(0,0)\notin\{\{6,9\},\{7,10\},\{6,10\}\}$.
Reflection in the middle column fixes $(1,0)$ and $(1,1)$, so the same
conclusion holds for $f(2,0)$.
\claimend
\claimlabel{cl:grid332}{$5\notin f(0,1)$, $5\notin f(1,0)$, and $5\notin f(2,1)$.}
If $5\in f(0,1)$ or $5\in f(1,0)$, then $\AcB{11}{f(0,1)\cup f(1,0)}\subseteq
\{0,7,8,9,10,11\}$ (since $2\in f(1,0)$). As $f(0,0)\subseteq\AcB{11}{f(0,1)\cup f(1,0)}$, and
$f(0,0)\cap\{0,11\}=\emptyset$ (since $f(1,1)=\{0,11\}$), we must have $f(0,0)\subseteq
\{7,8,9,10\}$. However, this implies that $f(0,0)=\{7,10\}$, contradicting Claim~\ref{cl:grid331}. Hence $5\notin f(0,1)$ and $5\notin f(1,0)$. By a similar argument,
we also have $5\notin f(2,1)$. Hence $5\notin f(0,1)$, $5\notin f(1,0)$, and $5\notin f(2,1)$.
\claimend

Now, as $\bigcup_{(i,j)\in N((1,1))}f(i,j)=[2,9]$, by Claim~\ref{cl:grid332}, we must have $5\in
f(1,2)$. The label $4$ cannot occur together with $2$ or $5$ at the same
vertex, so either $4\in f(0,1)$ or $4\in f(2,1)$. Reflecting in the middle
column if necessary, we may assume that $4\in f(0,1)$. In this case, as $f(0,0)\subseteq\AcB{11}{f(0,1)\cup f(1,0)}\subseteq
\{0,6,7,8,9,10,11\}$, and $f(0,0)\cap\{0,11\}=\emptyset$ (since $f(1,1)=\{0,11\}$), we have
$f(0,0)\subseteq\{6,7,8,9,10\}$. However, this implies that $f(0,0)\in\{\{6,9\},\{7,10\},\{6,10\}\}$,
contradicting Claim~\ref{cl:grid331}. Thus, no such labeling exists, and so
$\blam^2(P_3\cp P_3)\neq11$. Hence $\blam^2(P_3\cp P_3)\geq12$.
\end{proof}

\begin{theorem}\label{thm:grids}
For $m\geq n\geq2$ with $(m,n)\notin\{(3,3),(4,3)\}$,
\[
\blam^2(P_m\cp P_n)=\begin{cases}
10,&\text{if }m=n=2,\\
11,&\text{if }n=2\text{ and }m\geq3,\\
13,&\text{if }n\geq3.
\end{cases}
\]
Moreover, $12\leq\blam^2(P_3\cp P_3)\leq\blam^2(P_4\cp P_3)\leq13$.
\end{theorem}

\begin{proof}
Since $P_2\cp P_2$ is isomorphic to $C_4$, Theorem~\ref{thm:cycles} gives
$\blam^2(P_2\cp P_2)=10$. For $m\geq3$, let $k=21\lceil m/21\rceil$. Then
$k\geq m$, and $k$ is divisible by both $3$ and $7$. The inclusion of
$P_m\cp P_n$ as a subgraph of $C_k\cp P_n$, together with
Lemma~\ref{lem:subgraph} and Theorems~\ref{thm:cyclicladder} and~\ref{thm:cylinder},
gives
\[
\begin{aligned}
\blam^2(P_m\cp P_2)&\leq\blam^2(C_k\cp P_2)=11,\\
\blam^2(P_m\cp P_n)&\leq\blam^2(C_k\cp P_n)=13\qquad(n\geq3).
\end{aligned}
\]
For $n=2$ and $m\geq3$, the subgraph $P_3\cp P_2$ and Lemma~\ref{lem:grid32}
give the matching lower bound $11$.

Now let $m\geq n\geq3$ and $(m,n)\notin\{(3,3),(4,3)\}$. If $n=3$, then
$m\geq5$, and the vertices $(1,1)$, $(2,1)$ and $(3,1)$ all have degree $4$
and are pairwise at distance at most $2$. If $n\geq4$, then the same
properties hold for $(1,1)$, $(1,2)$ and $(2,1)$. Corollary~\ref{cor:majorvertices}
therefore gives $\blam^2(P_m\cp P_n)\geq13$ in both cases. Finally,
Lemma~\ref{lem:grid33}, the inclusion $P_3\cp P_3\subseteq P_4\cp P_3$, and the
upper bound already proved give
$12\leq\blam^2(P_3\cp P_3)\leq\blam^2(P_4\cp P_3)\leq13$.
\end{proof}
\medskip
\noindent\textbf{Remark.}
An exhaustive computer search shows that $P_3\cp P_3$ admits no
$2$-fold $12$-$\Lb(3,2,1)$-labeling. Together with the upper bound
in Theorem~\ref{thm:grids}, this yields
$\blam^2(P_3\cp P_3)=13$.
Since $P_3\cp P_3$ is a subgraph of $P_4\cp P_3$, the same
upper bound also gives $\blam^2(P_4\cp P_3)=13$.

Figures~\ref{fig:ladder} and~\ref{fig:grid} illustrate the optimal labelings
obtained by restricting the periodic constructions used above to
$P_2\cp P_9$ and $P_4\cp P_9$, respectively.

\begin{figure}[htbp]
\centering
\begin{tikzpicture}[x=1bp,y=1bp,line width=.8pt]
\coordinate (v0) at (0.000,19.925);
\coordinate (v1) at (40.000,19.925);
\coordinate (v2) at (80.000,19.925);
\coordinate (v3) at (120.000,19.925);
\coordinate (v4) at (160.000,19.925);
\coordinate (v5) at (200.000,19.925);
\coordinate (v6) at (240.000,19.925);
\coordinate (v7) at (280.000,19.925);
\coordinate (v8) at (320.000,19.925);
\coordinate (v9) at (0.000,54.794);
\coordinate (v10) at (40.000,54.794);
\coordinate (v11) at (80.000,54.794);
\coordinate (v12) at (120.000,54.794);
\coordinate (v13) at (160.000,54.794);
\coordinate (v14) at (200.000,54.794);
\coordinate (v15) at (240.000,54.794);
\coordinate (v16) at (280.000,54.794);
\coordinate (v17) at (320.000,54.794);
\draw (v0)--(v1);
\draw (v0)--(v9);
\draw (v1)--(v2);
\draw (v1)--(v10);
\draw (v2)--(v3);
\draw (v2)--(v11);
\draw (v3)--(v4);
\draw (v3)--(v12);
\draw (v4)--(v5);
\draw (v4)--(v13);
\draw (v5)--(v6);
\draw (v5)--(v14);
\draw (v6)--(v7);
\draw (v6)--(v15);
\draw (v7)--(v8);
\draw (v7)--(v16);
\draw (v8)--(v17);
\draw (v9)--(v10);
\draw (v10)--(v11);
\draw (v11)--(v12);
\draw (v12)--(v13);
\draw (v13)--(v14);
\draw (v14)--(v15);
\draw (v15)--(v16);
\draw (v16)--(v17);
\draw[fill=white] (v0) circle[radius=6.974bp];
\draw[fill=white] (v1) circle[radius=6.974bp];
\draw[fill=white] (v2) circle[radius=6.974bp];
\draw[fill=white] (v3) circle[radius=6.974bp];
\draw[fill=white] (v4) circle[radius=6.974bp];
\draw[fill=white] (v5) circle[radius=6.974bp];
\draw[fill=white] (v6) circle[radius=6.974bp];
\draw[fill=white] (v7) circle[radius=6.974bp];
\draw[fill=white] (v8) circle[radius=6.974bp];
\draw[fill=white] (v9) circle[radius=6.974bp];
\draw[fill=white] (v10) circle[radius=6.974bp];
\draw[fill=white] (v11) circle[radius=6.974bp];
\draw[fill=white] (v12) circle[radius=6.974bp];
\draw[fill=white] (v13) circle[radius=6.974bp];
\draw[fill=white] (v14) circle[radius=6.974bp];
\draw[fill=white] (v15) circle[radius=6.974bp];
\draw[fill=white] (v16) circle[radius=6.974bp];
\draw[fill=white] (v17) circle[radius=6.974bp];
\node[anchor=base,inner sep=0pt,outer sep=0pt,text=red] at (0.000,0.000) {$\{0,6\}$};
\node[anchor=base,inner sep=0pt,outer sep=0pt,text=red] at (40.000,0.000) {$\{2,8\}$};
\node[anchor=base,inner sep=0pt,outer sep=0pt,text=red] at (80.000,0.000) {$\{4,10\}$};
\node[anchor=base,inner sep=0pt,outer sep=0pt,text=red] at (120.000,0.000) {$\{0,6\}$};
\node[anchor=base,inner sep=0pt,outer sep=0pt,text=red] at (160.000,0.000) {$\{2,8\}$};
\node[anchor=base,inner sep=0pt,outer sep=0pt,text=red] at (200.000,0.000) {$\{4,10\}$};
\node[anchor=base,inner sep=0pt,outer sep=0pt,text=red] at (240.000,0.000) {$\{0,6\}$};
\node[anchor=base,inner sep=0pt,outer sep=0pt,text=red] at (280.000,0.000) {$\{2,8\}$};
\node[anchor=base,inner sep=0pt,outer sep=0pt,text=red] at (320.000,0.000) {$\{4,10\}$};
\node[anchor=base,inner sep=0pt,outer sep=0pt,text=red] at (0.000,69.738) {$\{3,9\}$};
\node[anchor=base,inner sep=0pt,outer sep=0pt,text=red] at (40.000,69.738) {$\{5,11\}$};
\node[anchor=base,inner sep=0pt,outer sep=0pt,text=red] at (80.000,69.738) {$\{1,7\}$};
\node[anchor=base,inner sep=0pt,outer sep=0pt,text=red] at (120.000,69.738) {$\{3,9\}$};
\node[anchor=base,inner sep=0pt,outer sep=0pt,text=red] at (160.000,69.738) {$\{5,11\}$};
\node[anchor=base,inner sep=0pt,outer sep=0pt,text=red] at (200.000,69.738) {$\{1,7\}$};
\node[anchor=base,inner sep=0pt,outer sep=0pt,text=red] at (240.000,69.738) {$\{3,9\}$};
\node[anchor=base,inner sep=0pt,outer sep=0pt,text=red] at (280.000,69.738) {$\{5,11\}$};
\node[anchor=base,inner sep=0pt,outer sep=0pt,text=red] at (320.000,69.738) {$\{1,7\}$};
\end{tikzpicture}
\caption{An optimal $2$-fold $\Lb(3,2,1)$-labeling of $P_2\cp P_9$.}\label{fig:ladder}
\end{figure}
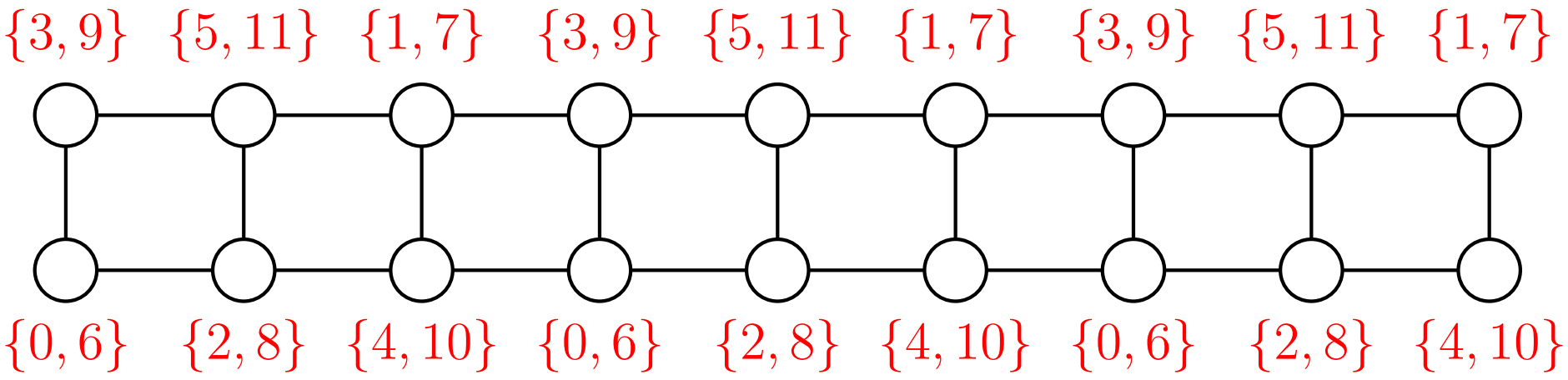

\begin{figure}[htbp]
\centering
\begin{tikzpicture}[x=1bp,y=1bp,line width=.8pt]
\coordinate (v0) at (0,0);
\coordinate (v1) at (48,0);
\coordinate (v2) at (96,0);
\coordinate (v3) at (144,0);
\coordinate (v4) at (192,0);
\coordinate (v5) at (240,0);
\coordinate (v6) at (288,0);
\coordinate (v7) at (336,0);
\coordinate (v8) at (384,0);
\coordinate (v9) at (0,50);
\coordinate (v10) at (48,50);
\coordinate (v11) at (96,50);
\coordinate (v12) at (144,50);
\coordinate (v13) at (192,50);
\coordinate (v14) at (240,50);
\coordinate (v15) at (288,50);
\coordinate (v16) at (336,50);
\coordinate (v17) at (384,50);
\coordinate (v18) at (0,100);
\coordinate (v19) at (48,100);
\coordinate (v20) at (96,100);
\coordinate (v21) at (144,100);
\coordinate (v22) at (192,100);
\coordinate (v23) at (240,100);
\coordinate (v24) at (288,100);
\coordinate (v25) at (336,100);
\coordinate (v26) at (384,100);
\coordinate (v27) at (0,150);
\coordinate (v28) at (48,150);
\coordinate (v29) at (96,150);
\coordinate (v30) at (144,150);
\coordinate (v31) at (192,150);
\coordinate (v32) at (240,150);
\coordinate (v33) at (288,150);
\coordinate (v34) at (336,150);
\coordinate (v35) at (384,150);
\draw (v0)--(v1);
\draw (v0)--(v9);
\draw (v1)--(v2);
\draw (v1)--(v10);
\draw (v2)--(v3);
\draw (v2)--(v11);
\draw (v3)--(v4);
\draw (v3)--(v12);
\draw (v4)--(v5);
\draw (v4)--(v13);
\draw (v5)--(v6);
\draw (v5)--(v14);
\draw (v6)--(v7);
\draw (v6)--(v15);
\draw (v7)--(v8);
\draw (v7)--(v16);
\draw (v8)--(v17);
\draw (v9)--(v10);
\draw (v9)--(v18);
\draw (v10)--(v11);
\draw (v10)--(v19);
\draw (v11)--(v12);
\draw (v11)--(v20);
\draw (v12)--(v13);
\draw (v12)--(v21);
\draw (v13)--(v14);
\draw (v13)--(v22);
\draw (v14)--(v15);
\draw (v14)--(v23);
\draw (v15)--(v16);
\draw (v15)--(v24);
\draw (v16)--(v17);
\draw (v16)--(v25);
\draw (v17)--(v26);
\draw (v18)--(v19);
\draw (v18)--(v27);
\draw (v19)--(v20);
\draw (v19)--(v28);
\draw (v20)--(v21);
\draw (v20)--(v29);
\draw (v21)--(v22);
\draw (v21)--(v30);
\draw (v22)--(v23);
\draw (v22)--(v31);
\draw (v23)--(v24);
\draw (v23)--(v32);
\draw (v24)--(v25);
\draw (v24)--(v33);
\draw (v25)--(v26);
\draw (v25)--(v34);
\draw (v26)--(v35);
\draw (v27)--(v28);
\draw (v28)--(v29);
\draw (v29)--(v30);
\draw (v30)--(v31);
\draw (v31)--(v32);
\draw (v32)--(v33);
\draw (v33)--(v34);
\draw (v34)--(v35);
\draw[fill=white] (v0) circle[radius=5bp];
\draw[fill=white] (v1) circle[radius=5bp];
\draw[fill=white] (v2) circle[radius=5bp];
\draw[fill=white] (v3) circle[radius=5bp];
\draw[fill=white] (v4) circle[radius=5bp];
\draw[fill=white] (v5) circle[radius=5bp];
\draw[fill=white] (v6) circle[radius=5bp];
\draw[fill=white] (v7) circle[radius=5bp];
\draw[fill=white] (v8) circle[radius=5bp];
\draw[fill=white] (v9) circle[radius=5bp];
\draw[fill=white] (v10) circle[radius=5bp];
\draw[fill=white] (v11) circle[radius=5bp];
\draw[fill=white] (v12) circle[radius=5bp];
\draw[fill=white] (v13) circle[radius=5bp];
\draw[fill=white] (v14) circle[radius=5bp];
\draw[fill=white] (v15) circle[radius=5bp];
\draw[fill=white] (v16) circle[radius=5bp];
\draw[fill=white] (v17) circle[radius=5bp];
\draw[fill=white] (v18) circle[radius=5bp];
\draw[fill=white] (v19) circle[radius=5bp];
\draw[fill=white] (v20) circle[radius=5bp];
\draw[fill=white] (v21) circle[radius=5bp];
\draw[fill=white] (v22) circle[radius=5bp];
\draw[fill=white] (v23) circle[radius=5bp];
\draw[fill=white] (v24) circle[radius=5bp];
\draw[fill=white] (v25) circle[radius=5bp];
\draw[fill=white] (v26) circle[radius=5bp];
\draw[fill=white] (v27) circle[radius=5bp];
\draw[fill=white] (v28) circle[radius=5bp];
\draw[fill=white] (v29) circle[radius=5bp];
\draw[fill=white] (v30) circle[radius=5bp];
\draw[fill=white] (v31) circle[radius=5bp];
\draw[fill=white] (v32) circle[radius=5bp];
\draw[fill=white] (v33) circle[radius=5bp];
\draw[fill=white] (v34) circle[radius=5bp];
\draw[fill=white] (v35) circle[radius=5bp];
\node[anchor=base west,inner sep=0pt,outer sep=0pt,text=red] at (6,-17) {$\{0,7\}$};
\node[anchor=base west,inner sep=0pt,outer sep=0pt,text=red] at (54,-17) {$\{2,9\}$};
\node[anchor=base west,inner sep=0pt,outer sep=0pt,text=red] at (102,-17) {$\{4,11\}$};
\node[anchor=base west,inner sep=0pt,outer sep=0pt,text=red] at (150,-17) {$\{6,13\}$};
\node[anchor=base west,inner sep=0pt,outer sep=0pt,text=red] at (198,-17) {$\{1,8\}$};
\node[anchor=base west,inner sep=0pt,outer sep=0pt,text=red] at (246,-17) {$\{3,10\}$};
\node[anchor=base west,inner sep=0pt,outer sep=0pt,text=red] at (294,-17) {$\{5,12\}$};
\node[anchor=base west,inner sep=0pt,outer sep=0pt,text=red] at (342,-17) {$\{0,7\}$};
\node[anchor=base west,inner sep=0pt,outer sep=0pt,text=red] at (390,-17) {$\{2,9\}$};
\node[anchor=base west,inner sep=0pt,outer sep=0pt,text=red] at (6,33) {$\{3,10\}$};
\node[anchor=base west,inner sep=0pt,outer sep=0pt,text=red] at (54,33) {$\{5,12\}$};
\node[anchor=base west,inner sep=0pt,outer sep=0pt,text=red] at (102,33) {$\{0,7\}$};
\node[anchor=base west,inner sep=0pt,outer sep=0pt,text=red] at (150,33) {$\{2,9\}$};
\node[anchor=base west,inner sep=0pt,outer sep=0pt,text=red] at (198,33) {$\{4,11\}$};
\node[anchor=base west,inner sep=0pt,outer sep=0pt,text=red] at (246,33) {$\{6,13\}$};
\node[anchor=base west,inner sep=0pt,outer sep=0pt,text=red] at (294,33) {$\{1,8\}$};
\node[anchor=base west,inner sep=0pt,outer sep=0pt,text=red] at (342,33) {$\{3,10\}$};
\node[anchor=base west,inner sep=0pt,outer sep=0pt,text=red] at (390,33) {$\{5,12\}$};
\node[anchor=base west,inner sep=0pt,outer sep=0pt,text=red] at (6,83) {$\{6,13\}$};
\node[anchor=base west,inner sep=0pt,outer sep=0pt,text=red] at (54,83) {$\{1,8\}$};
\node[anchor=base west,inner sep=0pt,outer sep=0pt,text=red] at (102,83) {$\{3,10\}$};
\node[anchor=base west,inner sep=0pt,outer sep=0pt,text=red] at (150,83) {$\{5,12\}$};
\node[anchor=base west,inner sep=0pt,outer sep=0pt,text=red] at (198,83) {$\{0,7\}$};
\node[anchor=base west,inner sep=0pt,outer sep=0pt,text=red] at (246,83) {$\{2,9\}$};
\node[anchor=base west,inner sep=0pt,outer sep=0pt,text=red] at (294,83) {$\{4,11\}$};
\node[anchor=base west,inner sep=0pt,outer sep=0pt,text=red] at (342,83) {$\{6,13\}$};
\node[anchor=base west,inner sep=0pt,outer sep=0pt,text=red] at (390,83) {$\{1,8\}$};
\node[anchor=base west,inner sep=0pt,outer sep=0pt,text=red] at (6,133) {$\{2,9\}$};
\node[anchor=base west,inner sep=0pt,outer sep=0pt,text=red] at (54,133) {$\{4,11\}$};
\node[anchor=base west,inner sep=0pt,outer sep=0pt,text=red] at (102,133) {$\{6,13\}$};
\node[anchor=base west,inner sep=0pt,outer sep=0pt,text=red] at (150,133) {$\{1,8\}$};
\node[anchor=base west,inner sep=0pt,outer sep=0pt,text=red] at (198,133) {$\{3,10\}$};
\node[anchor=base west,inner sep=0pt,outer sep=0pt,text=red] at (246,133) {$\{5,12\}$};
\node[anchor=base west,inner sep=0pt,outer sep=0pt,text=red] at (294,133) {$\{0,7\}$};
\node[anchor=base west,inner sep=0pt,outer sep=0pt,text=red] at (342,133) {$\{2,9\}$};
\node[anchor=base west,inner sep=0pt,outer sep=0pt,text=red] at (390,133) {$\{4,11\}$};
\end{tikzpicture}
\caption{An optimal $2$-fold $\Lb(3,2,1)$-labeling of $P_4\cp P_9$.}\label{fig:grid}
\end{figure}

\section{\texorpdfstring{$2$-fold $\Lb(3,2,1)$-labeling number of trees}{2-fold L-bar(3,2,1)-labeling number of trees}}\label{sec:trees}

We study the $2$-fold $\Lb(3,2,1)$-labeling numbers of trees in this section.
Griggs and Yeh~\cite{griggs1992} proved the general bound in the following
theorem. The additional conclusion for trees of diameter at most $3$ also
follows directly from labelings of stars and double stars.

\begin{theorem}\label{thm:treeordinary}
Let $T$ be a tree with maximum degree $\Delta\geq1$. Then $\lambda(T)$
is either $\Delta+1$ or $\Delta+2$. Moreover, $\lambda(T)=\Delta+1$ if $\diam(T)\leq3$.
\end{theorem}

For completeness, the small-diameter assertion can be verified as follows.
For a star, assign $0$ to its center and distinct labels from $[2,\Delta+1]$
to its leaves; this also covers $K_2$. For a double star, assign $0$ and
$\Delta+1$ to the two centers, assign distinct labels from $[2,\Delta]$ to the
leaves adjacent to the first center, and assign distinct labels from
$[1,\Delta-1]$ to the leaves adjacent to the second center. These labelings
have span at most $\Delta+1$, which is the lower bound forced by a vertex of
degree $\Delta$ and its neighbors.

\begin{lemma}\label{lem:treeextendable}
Every tree $T$ with maximum degree $\Delta$ admits a $(\Delta+2)$-$L(2,1)$-labeling $f$ such that $\{f(u),f(v)\}\neq\{0,\Delta+2\}$ for all $uv\in E(T)$.
\end{lemma}

\begin{proof}
We use induction on $N=|V(T)|$. If $N=1$, assign the only vertex label $0$;
if $N=2$, assign the two vertices labels $0$ and $2$. Assume that $N\geq3$
and that the conclusion holds for all trees with fewer than $N$ vertices.
Write $M=\Delta+2$. If $\diam(T)\leq3$, the labelings described after
Theorem~\ref{thm:treeordinary} use only labels in $[0,\Delta+1]$ and hence have
the required property. We may therefore assume that $d=\diam(T)\geq4$.
Choose a diameter path $u_0u_1\ldots u_d$ and, by reversing its order if
necessary, assume that $\deg(u_1)\geq\deg(u_{d-1})$. Put $w=u_{d-1}$,
$z=u_{d-2}$ and $S=N(w)-\{z\}=\{v_1,\ldots,v_l\}$. Every vertex in $S$ is a
leaf, since otherwise there would be a path longer than the chosen diameter
path. Moreover, $1\leq l=\deg(w)-1\leq\Delta-1$.

The graph $T'=T-S$ is a smaller tree and has maximum degree $\Delta$.
Indeed, among retained vertices only the degree of $w$ changes. If $w$ has
degree $\Delta$ in $T$, then $u_1$ also has degree $\Delta$ and its degree is
unchanged, because $d\geq4$; if $w$ is not a major vertex, every major vertex
is retained with its degree unchanged. By the induction hypothesis, $T'$
admits an $M$-$L(2,1)$-labeling $f'$ without an edge labeled $0$ and $M$.
Replacing $f'$ by $M-f'$ if necessary preserves all absolute label
differences and this edge condition, so we may assume that $x=f'(w)\neq M$.
Let
\[
B=\AcB{M}{\{x\}}-\{f'(z)\}=\{b_1,\ldots,b_{l'}\},
\qquad b_1<\cdots<b_{l'}.
\]
Since $z$ is adjacent to $w$, its label lies outside $\{x-1,x,x+1\}$.
Consequently $l'=\Delta$ if $x=0$, and $l'=\Delta-1$ if $1\leq x\leq M-1$.
In particular, $l\leq l'$. Extend $f'$ to $T$ by setting $f(v_i)=b_i$ for
$1\leq i\leq l$ and retaining $f=f'$ on $V(T')$. Each new leaf has label
difference at least $2$ from $w$, has label different from that of $z$, and
has label different from every other new leaf. These are all the new
distance-$1$ and distance-$2$ conditions, so $f$ is an $M$-$L(2,1)$-labeling.
If $x=0$, then $l\leq\Delta-1<l'$, and the choice of the $l$ smallest elements
of $B$ gives $f(v_i)<M$ for every new leaf. If $1\leq x\leq M-1$, no edge
incident with $w$ can have labels $0$ and $M$. The old edges retain the
required property by induction. Thus the conclusion holds for $|V(T)|=N$,
completing the induction.
\end{proof}

\begin{corollary}\label{cor:treeextendable}
For any tree $T$ with maximum degree $\Delta$, if $\lambda(T)=\Delta+2$,
then $T$ is $(\Delta+2)$-extendable.
\end{corollary}

\begin{theorem}\label{thm:trees}
Let $T$ be a tree with maximum degree $\Delta\geq3$. Then $2\Delta+3\leq
\blam^2(T)\leq2\Delta+5$.
\end{theorem}

\begin{proof}
By Lemma~\ref{lem:degreebound}, we have $\blam^2(T)\geq2\Delta+3$. By Corollary~\ref{cor:extendablebound}, Theorem
\ref{thm:treeordinary} and Corollary~\ref{cor:treeextendable}, we also have that $\blam^2(T)\leq2\Delta+4$ when $\lambda(T)=\Delta+1$,
and $\blam^2(T)\leq2\Delta+5$ when $\lambda(T)=\Delta+2$. Thus $2\Delta+3\leq\blam^2(T)\leq2\Delta+5$
for any tree $T$ with maximum degree $\Delta\geq3$.
\end{proof}

\begin{figure}[htbp]
\centering
\begin{tikzpicture}[x=1bp,y=1bp,line width=.8pt]
\coordinate (v0) at (19.527,19.527);
\coordinate (v1) at (59.377,19.527);
\coordinate (v2) at (99.228,19.527);
\coordinate (v3) at (139.078,19.527);
\coordinate (v4) at (178.929,19.527);
\coordinate (v5) at (39.452,69.340);
\coordinate (v6) at (99.228,69.340);
\coordinate (v7) at (159.004,69.340);
\coordinate (v8) at (99.228,119.153);
\coordinate (v9) at (238.705,19.527);
\coordinate (v10) at (278.555,19.527);
\coordinate (v11) at (318.406,19.527);
\coordinate (v12) at (358.256,19.527);
\coordinate (v13) at (398.107,19.527);
\coordinate (v14) at (258.630,69.340);
\coordinate (v15) at (318.406,69.340);
\coordinate (v16) at (378.182,69.340);
\coordinate (v17) at (318.406,119.153);
\draw (v8)--(v5);
\draw (v8)--(v6);
\draw (v8)--(v7);
\draw (v5)--(v0);
\draw (v5)--(v1);
\draw (v6)--(v2);
\draw (v7)--(v3);
\draw (v7)--(v4);
\draw (v17)--(v14);
\draw (v17)--(v15);
\draw (v17)--(v16);
\draw (v14)--(v9);
\draw (v14)--(v10);
\draw (v15)--(v11);
\draw (v16)--(v12);
\draw (v16)--(v13);
\draw[fill=white] (v0) circle[radius=7.970bp];
\draw[fill=white] (v1) circle[radius=7.970bp];
\draw[fill=white] (v2) circle[radius=7.970bp];
\draw[fill=white] (v3) circle[radius=7.970bp];
\draw[fill=white] (v4) circle[radius=7.970bp];
\draw[fill=white] (v5) circle[radius=7.970bp];
\draw[fill=white] (v6) circle[radius=7.970bp];
\draw[fill=white] (v7) circle[radius=7.970bp];
\draw[fill=white] (v8) circle[radius=7.970bp];
\draw[fill=white] (v9) circle[radius=7.970bp];
\draw[fill=white] (v10) circle[radius=7.970bp];
\draw[fill=white] (v11) circle[radius=7.970bp];
\draw[fill=white] (v12) circle[radius=7.970bp];
\draw[fill=white] (v13) circle[radius=7.970bp];
\draw[fill=white] (v14) circle[radius=7.970bp];
\draw[fill=white] (v15) circle[radius=7.970bp];
\draw[fill=white] (v16) circle[radius=7.970bp];
\draw[fill=white] (v17) circle[radius=7.970bp];
\node[anchor=base west,inner sep=0pt,outer sep=0pt,text=red] at (16.937,0.000) {$4$};
\node[anchor=base west,inner sep=0pt,outer sep=0pt,text=red] at (56.796,0.000) {$5$};
\node[anchor=base west,inner sep=0pt,outer sep=0pt,text=red] at (96.642,0.000) {$1$};
\node[anchor=base west,inner sep=0pt,outer sep=0pt,text=red] at (136.501,0.000) {$1$};
\node[anchor=base west,inner sep=0pt,outer sep=0pt,text=red] at (176.360,0.000) {$2$};
\node[anchor=base west,inner sep=0pt,outer sep=0pt,text=red] at (36.862,49.813) {$2$};
\node[anchor=base west,inner sep=0pt,outer sep=0pt,text=red] at (101.623,49.813) {$3$};
\node[anchor=base west,inner sep=0pt,outer sep=0pt,text=red] at (156.426,49.813) {$4$};
\node[anchor=base west,inner sep=0pt,outer sep=0pt,text=red] at (96.642,135.000) {$0$};
\node[anchor=base west,inner sep=0pt,outer sep=0pt,text=red] at (224.159,0.000) {$\{4,10\}$};
\node[anchor=base west,inner sep=0pt,outer sep=0pt,text=red] at (264.011,0.000) {$\{5,11\}$};
\node[anchor=base west,inner sep=0pt,outer sep=0pt,text=red] at (305.858,0.000) {$\{1,7\}$};
\node[anchor=base west,inner sep=0pt,outer sep=0pt,text=red] at (345.710,0.000) {$\{1,7\}$};
\node[anchor=base west,inner sep=0pt,outer sep=0pt,text=red] at (385.560,0.000) {$\{2,8\}$};
\node[anchor=base west,inner sep=0pt,outer sep=0pt,text=red] at (213.000,69.340) {$\{2,8\}$};
\node[anchor=base west,inner sep=0pt,outer sep=0pt,text=red] at (331.000,69.340) {$\{3,9\}$};
\node[anchor=base west,inner sep=0pt,outer sep=0pt,text=red] at (390.000,69.340) {$\{4,10\}$};
\node[anchor=base west,inner sep=0pt,outer sep=0pt,text=red] at (305.853,135.000) {$\{0,6\}$};
\end{tikzpicture}
\caption{A tree $T$ with $\Delta(T)=3$ and $\lambda(T)=5$: a $5$-extendable $L(2,1)$-labeling (left) and the corresponding $2$-fold $11$-$\Lb(3,2,1)$-labeling (right).}\label{fig:trees}
\end{figure}
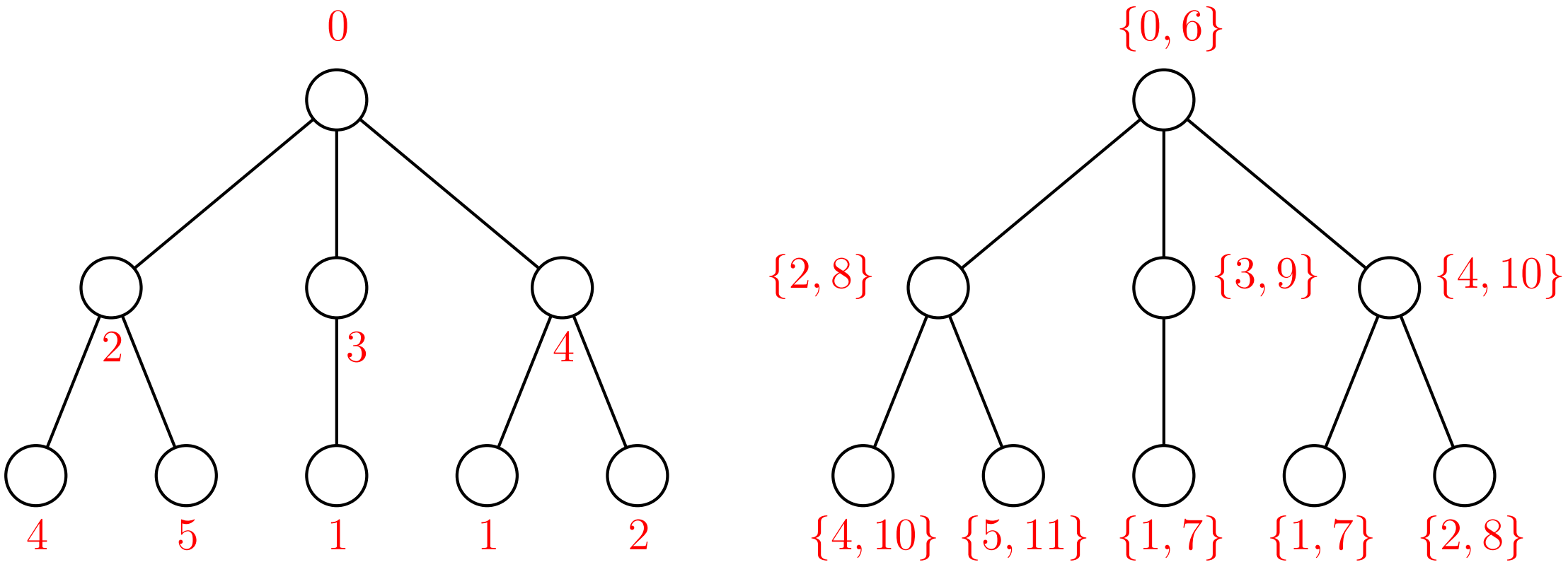

Figure~\ref{fig:trees} illustrates the construction in
Corollary~\ref{cor:extendablebound}: adding a second label shifted by $6$ to
each label of a $5$-extendable tree yields a $2$-fold labeling of span $11$.

\FloatBarrier 

\end{document}